\documentclass[reqno,colorlinks=true,citecolor=magenta,linkcolor=blue]{amsart}
\usepackage{graphicx} 

\usepackage{hyperref,times,titletoc} 
\usepackage{mathrsfs,amsmath}
\usepackage[numbers,compress,sort]{natbib}
\usepackage{amssymb,extarrows}
\usepackage{enumerate}
\usepackage[T1]{fontenc}   

\newtheorem{thm}{Theorem}[section]

\newtheorem{lem}[thm]{Lemma}

\theoremstyle{definition}

\newtheorem{rem}[thm]{Remark}

\newcommand{\be}{\begin{equation}\begin{aligned}}
\newcommand{\ee}{\end{aligned}\end{equation}}
\newcommand{\ben}{\begin{equation}\nonumber\begin{aligned}}

\newcommand{\E}{\mathbb{E}}

\renewcommand{\i}{{\rm i}}

\renewcommand{\leq}{\leqslant}
\renewcommand{\geq}{\geqslant}

\usepackage[mathlines]{lineno}

\title[]
{Limiting Behavior of Invariant Measures for Stochastic Fractional Reaction-Diffusion Equations with Infinite Delay and Nonlinear Multiplicative Noise on Unbounded Domains\footnote{This work was supported by  NSFC  (12501226 and 11971394) and Natural Science Foundation of Sichuan Province Grant No.2025ZNSFSC0068. }}

\author{}
\date{Nov. 10, 2026}


\begin{document}

 \maketitle

\centerline{\scshape Tianhao Zeng, Ruiyan Hu\footnote{Corresponding authors:
huruiyan@my.swjtu.edu.cn (R. Hu).}, Yusen Lin  }
\smallskip
{\footnotesize
 \centerline{School of Mathematics, Southwest Jiaotong University,}
 \centerline{ Chengdu, 610031, P. R. China}}
 \medskip

 \medskip

\begin{abstract}
This paper investigates the existence and upper semicontinuity of invariant measures for stochastic fractional reaction-diffusion equations with infinite delay driven by nonlinear multiplicative noise on $\mathbb R^n$. By establishing uniform estimates, equicontinuity in probability, and spatial and temporal tail estimates, we derive a tightness criterion for probability measures on the infinite-delay phase space $\mathcal C_r$. The existence of invariant measures is then proved using the Krylov-Bogolyubov theorem. Furthermore, we establish the upper semicontinuity of the set of invariant measures as the noise intensity tends to zero.

\end{abstract}

\qquad\;\text{AMS 2020. Mathematics Subject Classification.}  37L30, 37L60, 60G51.

\numberwithin{equation}{section}
\newtheorem{theorem}{Theorem}[section]
\newtheorem{main}{Main Theorem}
\newtheorem{lemma}[theorem]{Lemma}
\newtheorem{proposition}[theorem]{Proposition}
\newtheorem{corollary}[theorem]{Corollary}

\theoremstyle{definition}
\newtheorem{df}[theorem]{Definition}

\newtheorem{assumption}{Assumption}
\newtheorem{example}[theorem]{Example}

\theoremstyle{remark}
\newtheorem{rmk}[theorem]{Remark}

\setcounter{tocdepth}{2}
\tableofcontents

 \section{Introduction}
\setcounter{equation}{0}

In this paper, we investigate the dynamical behavior of the
following stochastic fractional reaction-diffusion equation
with infinite delay on $\mathbb R^n$:
\begin{equation}\label{a1}
\left\{\begin{array}{l}
du(t)+(-\Delta)^{\alpha} u(t)dt +\lambda u(t)dt
=h(x,u(t))dt+f(u_t)dt+g(x)dt\\+\varepsilon\sum\limits^{\infty}_{k=1}(\sigma_{1,k}(x)+\kappa(x) \sigma_{2,k}(u(t)))dW_k(t),\quad x\in\mathbb R^n,\ t>0,\\
\end{array}\right.
\end{equation}
subject to the initial condition
\begin{equation}\label{a2}
u(s)=\xi(s),\quad s\in(-\infty,0],
\end{equation}
where $(-\Delta)^{\alpha}$, with $\alpha\in(0,1)$,
denotes the fractional Laplacian, $\lambda>0$ is a
constant, $\varepsilon\in[0,1]$ represents the noise
intensity.
The function $h$ represents a superlinear reaction
term, while $f:\mathcal C_r\to H$ describes the
infinite-delay effect.
Moreover, $g,\sigma_{1,k}\in L^2(\mathbb R^n)$,
$\kappa\in L^2(\mathbb R^n)\cap L^\infty(\mathbb R^n)$,
and $\sigma_{2,k}:\mathbb R\to\mathbb R$ is a
nonlinear function for each $k\in\mathbb N$.
Finally, $\{W_k\}_{k\in\mathbb N}$ is a sequence
of independent two-sided real-valued standard
Wiener processes defined on a complete filtered
probability space
$(\Omega,\mathcal F,\{\mathcal F_t\}_{t\in\mathbb R},
\mathbb P)$ satisfying the usual conditions.

Fractional partial differential equations have attracted considerable attention due to their applications in physics and probability theory \cite{GM05,GM06,GMU06,J09,MK00,MK04}. Significant progress has been made in understanding their well-posedness and long-term dynamical behavior. For deterministic fractional equations, we refer to \cite{AT05,DPV,MK00,MK04}, while related developments in the stochastic setting can be found in \cite{LBXZ,W17,W19}. In particular, the existence and regularity of random attractors for stochastic fractional equations with $\alpha\in(0,1)$ have been investigated in \cite{GLWH18,LBLZ,LBXZ,LBLZ16,W17,WSW19}. The existence and asymptotic behavior of invariant and periodic measures for stochastic fractional reaction-diffusion equations with delay have also been studied in \cite{CW21,CW22,CW25}.
Nevertheless, to the best of our knowledge, the dynamical behavior of stochastic fractional equations with infinite delay remains unexplored in the existing literature. Motivated by this gap, the present paper aims to investigate this problem.

Time delays are ubiquitous in practical applications,
naturally giving rise to delay differential equations.
The long-term dynamics of stochastic systems with finite
delay have been extensively investigated in recent years;
see, for example, \cite{CMV14,N23,WLW}.
In the context of stochastic fractional reaction-diffusion
equations with finite delay, \cite{CW21} established
sufficient conditions for the existence and uniqueness
of invariant measures.
 Related questions concerning invariant measures for stochastic delay differential equations have also been addressed extensively in the literature, including \cite{CW21,CW22,CW25,LWW21,LWW22}.

Research on systems with infinite delay has evolved along two major directions. In the framework of stochastic partial differential equations, much of the existing work has focused on the construction and properties of random attractors; see \cite{CGSV08,CGSV10}. For deterministic infinite-delay equations, a broader theory has been developed, covering both attractors and invariant probability measures; representative contributions include \cite{CMV07,GMR14,MMR11,MRV11,WK13,WZC20}.
More recently, Li and Wang \cite{LW26} established the existence of invariant measures for stochastic reaction--diffusion equations with infinite delay driven by additive noise. Later, Li and Xu \cite{LW27} extended this line of research to stochastic systems with multiplicative noise and derived the corresponding ergodic results.
Following the existence argument developed in \cite{LW27}, we establish the existence of invariant measures.

 We also mention that upper semicontinuity issues for stochastic equations with infinite delay have been studied extensively in recent years; see, for example, \cite{LC19,YCL24}. A further objective of this paper is to analyze the dependence of invariant measures on the parameter $\varepsilon$. Upper semicontinuity of invariant measures with respect to perturbation parameters has been investigated for various stochastic models in \cite{CDJZ20,LWW21,LWW22}. Since the limiting equation may possess multiple invariant measures, the approach developed in \cite{LWW22} is adopted to establish upper semicontinuity of the family of invariant measures associated with system \eqref{a1}--\eqref{a2} as the noise intensity parameter tends to its limiting value.

The main difficulty in this paper lies in establishing
the tightness of the probability distributions of solution
segments in the infinite-delay phase space $\mathcal C_r$.
Since the fractional Sobolev embedding on the unbounded
domain $\mathbb R^n$ is not compact, uniform estimates
alone are insufficient to guarantee tightness.
Furthermore, the presence of infinite delay requires
additional control over the solution histories on
$(-\infty,0]$, while the nonlinear multiplicative noise
makes the derivation of uniform estimates more involved.
To overcome these difficulties, we establish uniform
estimates, equicontinuity in probability, and spatial
and temporal tail estimates for the solutions.
By combining these estimates with the local compactness
of fractional Sobolev embeddings on bounded domains
and the Arzel\`a--Ascoli theorem, we establish the
tightness of the probability distributions of solution
segments in $\mathcal C_r$.
This provides the essential compactness framework for
proving the existence and upper semicontinuity of
invariant measures.

The remainder of this paper is organized as follows.
Section $2$ introduces the necessary notation, preliminary
results, and assumptions. In Section $3$, we derive uniform
estimates, establish equicontinuity in probability, and
obtain spatial and temporal tail estimates for the solutions,
which together provide the compactness properties required
for the subsequent analysis. Section $4$ establishes the
existence of invariant measures for system
\eqref{a1}--\eqref{a2} by means of the Krylov-Bogolyubov
theorem. In Section $5$, we investigate the dependence of
the set of invariant measures on the noise intensity
parameter $\varepsilon$ and prove its upper semicontinuity
as $\varepsilon\to\varepsilon_0\in[0,1]$.
Finally, Section 6 contains the Appendix.

\section{Preliminaries }
\setcounter{equation}{0}

We begin this section by stating the necessary assumptions and then proceed to establish the
existence and uniqueness of a solution to the system \eqref{a1}-\eqref{a2}.

Next, we recall some concepts and notations of the fractional derivative and fractional Sobolev space. Let $\mathcal{S}$ be the Schwartz space of rapidly decaying $C^{\infty}$
functions on $\mathbb{R}^{n}$. Then for $0<\alpha<1$ and
$u\in\mathcal{S}$, the fractional Laplace operator
$(-\Delta)^{\alpha}$ is defined by
\begin{equation}\label{3.1}
(-\Delta)^{\alpha}u(x)
=
-\frac{1}{2}C(n,\alpha)
\int_{\mathbb{R}^{n}}
\frac{u(x+y)+u(x-y)-2u(x)}
{|y|^{n+2\alpha}}
\,dy,
\quad x\in\mathbb{R}^{n},
\end{equation}
where $C(n,\alpha)$ is a positive constant given by
\begin{equation}\label{3.2}
C(n,\alpha)
=
\frac{\alpha 4^{\alpha}
\Gamma\!\left(\frac{n+2\alpha}{2}\right)}
{\pi^{\frac{n}{2}}
\Gamma(1-\alpha)}.
\end{equation}
It is well known \cite{DPV} that for any $u\in\mathcal{S}$, we have
\begin{equation}\label{b2}
(-\Delta)^\alpha u
=
\mathcal{F}^{-1}
\left(
|\xi|^{2\alpha}(\mathcal{F}u)
\right),\ \xi\in\mathbb R^n,
\end{equation}
where $\mathcal{F} $ is the Fourier transform given by
\[
(\mathcal{F}u)(\xi)
=
\frac{1}{(2\pi)^{n/2}}
\int_{\mathbb{R}^{n}}
e^{-ix\cdot\xi}
u(x)\,dx,\ u\in \mathcal S,
\]
and $\mathcal{F}^{-1}$ is the inverse Fourier transform. For
$0<\alpha<1$, we define the fractional Sobolev space
$H^{\alpha}(\mathbb{R}^{n})$ by
\begin{equation}\label{3.5}
H^{\alpha}(\mathbb{R}^{n})
=
\left\{
u\in L^{2}(\mathbb{R}^{n}):
\int_{\mathbb{R}^{n}}
\int_{\mathbb{R}^{n}}
\frac{|u(x)-u(y)|^{2}}
{|x-y|^{n+2\alpha}}
\,dx\,dy
<\infty
\right\},
\end{equation}
endowed with the norm
\begin{equation}\label{3.6}
\|u\|_{H^{\alpha}(\mathbb{R}^{n})}
=
\left(
\int_{\mathbb{R}^{n}}
|u(x)|^{2}\,dx
+
\int_{\mathbb{R}^{n}}
\int_{\mathbb{R}^{n}}
\frac{|u(x)-u(y)|^{2}}
{|x-y|^{n+2\alpha}}
\,dx\,dy
\right)^{\frac12}.
\end{equation}
 Moreover,
we will consider the Gagliardo semi-norm of
$H^{\alpha}(\mathbb{R}^{n})$, denoted by
$\|\cdot\|_{\dot{H}^{\alpha}(\mathbb{R}^{n})}$, which is given by
\begin{equation}\label{3.7}
\|u\|_{\dot{H}^{\alpha}(\mathbb{R}^{n})}^{2}
=
\int_{\mathbb{R}^{n}}
\int_{\mathbb{R}^{n}}
\frac{|u(x)-u(y)|^{2}}
{|x-y|^{n+2\alpha}}
\,dx\,dy,
\qquad
u\in H^{\alpha}(\mathbb{R}^{n}).
\end{equation}
Therefore,
\[
\|u\|_{H^{\alpha}(\mathbb{R}^{n})}^{2}
=
\|u\|^{2}
+
\|u\|_{\dot{H}^{\alpha}(\mathbb{R}^{n})}^{2},
\qquad
\forall\,u\in H^{\alpha}(\mathbb{R}^{n}).
\]
Notice that $H^{\alpha}(\mathbb{R}^{n})$ is a Hilbert space with
inner product
\begin{equation}\label{3.8}
(u,v)_{H^{\alpha}(\mathbb{R}^{n})}
=
\int_{\mathbb{R}^{n}}
u(x)v(x)\,dx
+
\int_{\mathbb{R}^{n}}
\int_{\mathbb{R}^{n}}
\frac{(u(x)-u(y))(v(x)-v(y))}
{|x-y|^{n+2\alpha}}
\,dx\,dy,
\end{equation}
for $u,v\in H^{\alpha}(\mathbb{R}^{n})$.
In terms of \eqref{b2}, one can verify (see, e.g.,\cite{DPV}):
$$\|u\|_{H^{\alpha}(\mathbb{R}^{n})}^2=\|u\|^{2}+\frac{2}{C(n,\alpha)}\|(-\Delta)^{\frac{\alpha}{2}}u\|^2, \quad \forall u\in H^{\alpha}(\mathbb{R}^{n}),$$
and hence
$\left(\|u\|^{2}+
\|(-\Delta)^{\frac{\alpha}{2}}u\|^{2}\right)^{\frac{1}{2}}$  is an equivalent norm of $ H^{\alpha}(\mathbb{R}^{n})$.
For convenience, we denote $H = L^2(\mathbb R^n)$ with inner product $(\cdot, \cdot)$ and norm $\|\cdot\|$, and denote $V = H^{\alpha}(\mathbb R^n)$ with inner product $(\cdot, \cdot)_V$ and norm $\|\cdot\|_V$, respectively.
For a Banach  space $X$ its norm is denoted by $\|\cdot\|_X$ in particular, the $L^p(\mathbb R^n)$-norm is written as $\|\cdot\|_p$.
Finally $C((-\infty,0);H)$ denotes  the space of continuous functions from $(-\infty,0]$ to $H$. For $r>0$, we consider the following space
$$\mathcal C_r=\{\varphi\in C((-\infty,0];H):\exists\lim_{s\rightarrow-\infty}e^{rs}\varphi(s)\in H\},$$
which is a Polish space with the norm
$$\|\varphi\|_r:=\sup_{s\in(-\infty,0]}e^{rs}\|\varphi(s)\|.$$
Denote also
$$\mathcal H_r:=\{\varphi\in C((-\infty,0];V):\exists \lim_{s\rightarrow-\infty}e^{rs}\varphi(s)\in V\}.$$
We impose the following conditions on $h$ and $f$. We assume that $h$ is a nonlinear function
satisfying the following conditions: for all $x,y\in \mathbb R^n$, $s\in\mathbb R$  and $h(x,0)=0$
\begin{align}
&h(x,s)s\le-\lambda_1|s|^p+\psi_1(x),\label{a3}\\
&|h(x,s)|\le\psi_2(x)|s|^{p-1}+\psi_3(x),\label{a4}\\
&\frac{\partial h(x,s)}{\partial s}\le \psi_4(x),\label{a5}\\
&|h(x,s)-h(y,s)|\le |\psi_5(x)-\psi_5(y)|\label{a6},
\end{align}
where $\lambda_1>0$ and $p$ satisfies $2<p<\infty$ if $n\leq 2\alpha$, and $2<p\leq \frac{2n-2\alpha}{n-2\alpha}$ if $n>2\alpha$. Moreover, $\psi_1\in L^1(\mathbb R^n)$, $\psi_2\in L^\infty(\mathbb R^n)$, $\psi_3\in L^2(\mathbb R^n)$, $\psi_4\geq 0$, $\psi_4\in L^\infty(\mathbb R^n)\cap L^{\frac{2q}{2-q}}(\mathbb R^n)$ with $\frac1p+\frac1q=1$, and $\psi_5\in V$.
In addition, we
assume that $h(x,u)$ is locally Lipschitz continuous in $u$ with respect to $x \in \mathbb{R}^n$; that
is, for all $u_1, u_2 \in I$ and $x \in \mathbb{R}^n$, there exists a constant $L_I$ such that
\begin{equation}
|h(x,u_1) - h(x,u_2)| \leq L_I |u_1 - u_2|.
\end{equation}

We denote by $\mathcal M_0$ the set of probability measures on $(-\infty,0]$, namely  for any $\nu\in \mathcal M_0$, $\int^0_{-\infty}\nu (d\theta)=1$.
For any $\varkappa > 0$, let us further define $\mathcal{M}_{\varkappa}$ as follows:
\[
\mathcal M_{\varkappa}
=
\left\{
\nu\in\mathcal M_0:
\nu^{(\varkappa)}
:=
\int_{-\infty}^{0}
e^{-\varkappa\theta}\nu(d\theta)
<\infty
\right\}.
\]
Let $\beta>0$ and $\nu(d\theta)=\beta e^{\beta\theta}d\theta$. Clearly, for any $\varkappa<\beta$,
$$\nu^{(\varkappa)}:=\beta\int^0_{-\infty}e^{-\varkappa\theta}e^{\beta \theta}d\theta=\frac{\beta}{\beta-\varkappa}<\infty,$$
which implies $\nu\in\mathcal{M}_{\varkappa}$ for any $\varkappa<\beta$.

We need the following condition on the term $f$.

$(H1)$ The term $f:\mathcal C_r\to H$ satisfies that there exists constants $L_f$ and probability measures $\nu\in \mathcal M_{2r}$ such that
for any $\phi,\varphi\in\mathcal C_r$,
\begin{align}
\|f(\phi)-f(\varphi)\|^2\le L^2_f\int^0_{-\infty}\|\phi(s)-\varphi(s)\|^2\nu(ds).
\end{align}
We will consider on the Banach space $\mathcal C_r$ the operator $f:\mathcal C_r\to H$ defined as follows: for all $\varphi\in\mathcal C_r$ we
take $f$ as the element of $H$ given by
\begin{align}\label{b1}
f(\varphi)(x):=\int^0_{-\infty}F(s,\varphi(s)(x))ds,\ \text{for a.e.}\ x\in\mathbb R^n,
\end{align}
where the function $F:\mathbb R_{-}\times\mathbb R\to \mathbb R$ satisfies the following assumptions:

$(a)$ There exists a function $\iota:\mathbb R_{-}\to\mathbb R_+$ such that
$$|F(s,u)-F(s,v)|\le\iota(s)|u-v|,\ u,v\in\mathbb R,\  s\in\mathbb R_{-}.$$

$(b)$ The function $\iota$ satisfies that $\iota(\cdot)e^{-(r+\vartheta)\cdot}\in L^2(\mathbb R_{-})$ for certain $\vartheta>0$.

By \eqref{b1} we get
\begin{align}
\begin{split}
\|&f(\phi)-f(\varphi)\|^2\le \int_{\mathbb R^n}(\int^0_{-\infty}(F(s,\phi(s)(x))-F(s,\varphi(s)(x))ds)^2dx\\
&\le\int_{\mathbb R^n}(\int^0_{-\infty}\iota(s)|\phi(s)(x)-\varphi(s)(x)|ds)^2dx\\
&=\int_{\mathbb R^n}\left(\int^0_{-\infty}\iota(s)e^{-(r+\vartheta)s}e^{(r+\vartheta)s}|\phi(s)(x)-\varphi(s)(x)|ds\right)^2dx\\
&\le\int^0_{-\infty}\iota^2(s)e^{-2(r+\vartheta)s}ds\int_{\mathbb R^n}\int^0_{-\infty}e^{2(r+\vartheta)s}|\phi(s)(x)-\varphi(s)(x)|^2dsdx\\
&=\|\iota(\cdot)e^{-(r+\vartheta)\cdot}\|^2_{L^2(\mathbb R_{-})}\int^0_{-\infty}\int_{\mathbb R^n}e^{2(r+\vartheta)s}|\phi(s)(x)-\varphi(s)(x)|^2dxds\\
&=\|\iota(\cdot)e^{-(r+\vartheta)\cdot}\|^2_{L^2(\mathbb R_{-})}\int^0_{-\infty}e^{2(r+\vartheta)s}\|\phi(s)-\varphi(s)\|^2ds\\
&:=\|\iota(\cdot)e^{-(r+\vartheta)\cdot}\|^2_{L^2(\mathbb R_{-})}\frac{1}{2(r+\vartheta)}\int^0_{-\infty}\|\phi(s)-\varphi(s)\|^2\nu(ds),
\end{split}
\end{align}
where $\nu(ds)=2(r+\vartheta)e^{2(r+\vartheta)s}ds$. Clearly, $\nu\in\mathcal M_{2r}$.

Condition $(H1)$ implies that $f$ satisfies the following global Lipschitz and linear growth condition:
for any $\phi,\varphi\in \mathcal C_{r}$,
\begin{align}
\begin{split}
\|f(\phi)-f(\varphi)\|^2&\le L^2_f\int^0_{-\infty}e^{2rs}e^{-2rs}\|\phi(s)-\varphi(s)\|^2\nu(ds)\\
&\le L^2_f\left[\sup_{s\in(-\infty,0]}e^{2rs}\|\phi(s)-\varphi(s)\|^2\right]\int^0_{-\infty}e^{-2rs}\nu(ds)\\
&=L^2_f\|\phi-\varphi\|^2_r\nu^{(2r)}.
\end{split}
\end{align}
and
\begin{align}\label{b7}
\begin{split}
\|f(\phi)\|^2&\le 2L^2_f\int^0_{-\infty}\|\phi(s)\|^2\nu(ds)+2\|f(0)\|^2\\
&\le 2\nu^{(2r)}L^2_f\|\phi\|^2_r+2\|f(0)\|^2.
\end{split}
\end{align}

$(H2)$ For the diffusion terms, we assume that:
\begin{align}\label{b8}
\sum^{\infty}_{k=1}\|\sigma_{1,k}\|^2<\infty.
\end{align}

In addition, for every $k \in\mathbb N$, we assume that $\sigma_{2,k}:\mathbb R\to\mathbb R$ is
globally   Lipschitz continuous, with linearly growing rate; more precisely, for each
$k\in\mathbb N$, there exist positive constants $\alpha_k$ , $\beta_k$ and $\gamma_k$ such that for all $s, s_1, s_2\in\mathbb R$,
\begin{align}\label{b5}
|\sigma_{2,k}(s_1)-\sigma_{2,k}(s_2)|\le\alpha_k|s_1-s_2|,
\end{align}
and
\begin{align}\label{b6}
|\sigma_{2,k}(s)|\le\beta_k+\gamma_k|s|,
\end{align}
where
\begin{align}\label{b3}
\sum^{\infty}_{k=1}(\alpha^2_k+\beta^2_k)<\infty\quad \text{and} \quad \|\kappa\|^2_{L^{\infty}(\mathbb R^n)}\sum^{\infty}_{k=1}(\alpha^2_k+\gamma^2_k)<\frac{\lambda}{16}.
\end{align}

$(H3)$
\ $
2\lambda- 1  - L_f^2 \nu^{(2r)}- 4\|\kappa\|_{L^{\infty}}^2
\sum_{k=1}^{\infty}\gamma_k^2>0.
$

\begin{df}\label{b4}
Suppose $\xi \in L^2_{\mathcal F_0}(\Omega, \mathcal C_r)$, where $ L^2_{\mathcal F_0}(\Omega, \mathcal C_r)$ stands for
the space of all $\mathcal{F}_0$-measurable, $\mathcal C_r$-valued random variables $\phi$ with
$E(\|\phi\|^2_r) < \infty$. Then for all $T > 0$, a continuous $H$-valued
stochastic process $u(t)$, $t \in (-\infty, T]$, is called a solution of
system \eqref{a1}-\eqref{a2} if $(u(t))_{t \geq 0}$ is $\mathcal{F}_t$-adapted, $u_0 = \xi$,
$$u \in L^2(\Omega, C((-\infty, T); H)) \cap L^2(\Omega, L^2(0, T; V)) \cap L^p(\Omega, L^p(0, T; L^p(\mathbb R^n)))$$
and for each $t \geq 0$ and $\chi \in V\cap L^p(\mathbb R^n)$,
\begin{align*}
(u(t), \chi) &+ \int_0^t ( (-\Delta)^{\frac{\alpha}{2}} u(s), (-\Delta)^{\frac{\alpha}{2}}\chi ) ds+\lambda\int_0^t ( u(s), \chi ) ds\\
 &= ( \xi(0), \chi) + \int_0^t ( h(\cdot, u(s)), \chi ) ds
 + \int_0^t( f(u_s), \chi) ds + \int_0^t (g(\cdot), \chi) ds&\\
  &+  \varepsilon\sum^{\infty}_{k=1}\int_0^t ( \chi, \sigma_{1,k}(\cdot)+\kappa(\cdot) \sigma_{2,k}(u(s))  )dW_k(s)
\end{align*}
$P$-almost surely.
\end{df}
By the arguments of \cite{LW27,W19},
one can show that under  Assumptions \eqref{a3}-\eqref{b3} and
$(H1)$-$(H2)$, the system \eqref{a1}-\eqref{a2} possesses a unique solution in the sense
of Definition \ref{b4}. This solution is denoted by $u(t, \xi)$, or simply $u(t)$
when no confusion arises. $u_t( \xi)$ is the segment of the solution $u(t, \xi)$
given by $u_t( \xi)(s) = u(t+s, \xi)$, for all $s \in (-\infty, 0]$. The letters $c$ and $c_i (i = 1, 2, \cdots)$ are generic positive
constants which may change their values from line to line or even in the same line.

\section{Uniform Estimates}
\setcounter{equation}{0}

This section is devoted to
the  uniform estimates of the solutions of problem
\eqref{a1}-\eqref{a2} which are needed to
show the
tightness of a family of probability distributions of $u_t$ in $
\mathcal C_r.$

 \subsection{Uniform estimates in $L^2(\Omega,H)$}
 The following lemma provides the $L^2(\Omega,H)$ estimate of the solution to the equation.
\begin{lem}\label{c7}
Suppose \eqref{a3}-\eqref{b3} and $(H1)$-$(H3)$ hold. Then there exist a $0 < \gamma < 2r$
such that for $\xi \in L^2_{\mathcal F_0}(\Omega,C_r)$ and $t \geq 0$,
\begin{align}\label{c18}
\begin{split}
&\mathbb E(\| u(t) \|^2) +\mathbb E\left( \int_0^t e^{-\gamma(t-s)} \| u(s) \|_{p}^p ds \right) +\mathbb E\left( \int_0^t e^{-\gamma(t-s)} \|(-\Delta)^{\frac{\alpha}{2}} u(s) \|^2 ds \right) \\
&\leq M_1 \mathbb E(\| \xi \|_{r}^2) e^{-\gamma t} + M_1,
\end{split}
\end{align}
where $M_1$ is independent of $\xi$ and $\varepsilon$.
\end{lem}
\begin{proof}
$(H3)$ implies that there exist sufficiently small positive constants  $0 < \gamma < 2r$ and $ \delta_1$, $\delta_2$
such that
\begin{align}
2\lambda - \gamma - 1  - L_f^2 \nu^{(\gamma)} - \delta_2-\delta_1 - 4\|\kappa\|_{L^{\infty}}^2
\sum_{k=1}^{\infty}\gamma_k^2 > 0.
\end{align}

By \eqref{a1} and It\^o's formula, we get for $t \ge0$,
\begin{align}
\begin{split}
&e^{\gamma t} \| u(t) \|^2+ 2 \int_0^t e^{\gamma s} \| (-\Delta)^{\frac{\alpha}{2}} u(s) \|^2 ds + 2\lambda \int_0^t e^{\gamma s} \| u(s) \|^2 ds - \gamma \int_0^t e^{\gamma s} \| u(s) \|^2 ds \\
&= \| \xi(0) \|^2 + 2 \int_0^t e^{\gamma s} (u(s), h(\cdot, u(s))) ds + 2 \int_0^t e^{\gamma s} (u(s), f(u_s)) ds \\
&\quad + 2 \int_0^t e^{\gamma s} (u(s), g(\cdot)) ds + \varepsilon^2 \sum_{k=1}^{\infty}\int_0^t e^{\gamma s} \| \sigma_{1,k}
+\kappa\sigma_{2,k}(u(s)) \|^2 ds \\
&\quad + 2 \varepsilon\sum_{k=1}^{\infty} \int_0^t e^{\gamma s} (u(s), \sigma_{1,k}
+\kappa\sigma_{2,k}(u(s))) d{W_k}(s)).
\end{split}
\end{align}
Taking the expectation, we obtain for $t \geq 0$
\begin{align}\label{c1}
\begin{split}
& \mathbb E \left( e^{\gamma t} \| u(t) \|^2 \right) + 2 \mathbb E \left( \int_0^t e^{\gamma s} \| (-\Delta)^{\frac{\alpha}{2}}u(s) \|^2 ds \right) \\
&= \mathbb E \left(\| \xi(0) \|^2\right) + (\gamma - 2\lambda) \mathbb E \left( \int_0^t e^{\gamma s} \| u(s) \|^2 ds \right) \\
&\quad + 2 \mathbb E  \left( \int_0^t e^{\gamma s} (u(s), h(\cdot, u(s))) ds \right) + 2\mathbb E  \left( \int_0^t e^{\gamma s} (u(s), f(u_s)) ds \right) \\
&\quad + 2 \mathbb E \left( \int_0^t e^{\gamma s} (u(s), g(\cdot)) ds \right) +\ \varepsilon^2 \sum_{k=1}^{\infty}\mathbb E  \left(\int_0^t e^{\gamma s} \| \sigma_{1,k}
+\kappa\sigma_{2,k}(u(s)) \|^2 ds\right).
\end{split}
\end{align}
By \eqref{a3}, the third term on the right-hand side of \eqref{c1} admits the bound
\begin{align}\label{c4}
\begin{split}
&  2\mathbb E\left( \int_0^t e^{\gamma s} (u(s), h(\cdot, u(s))) ds \right) \\
&\leq -2 \lambda_1 \mathbb E \left( \int_0^t e^{\gamma s} \| u(s) \|_{p}^p ds \right) + 2 \| \psi_1(\cdot) \|_1 \int_0^t e^{\gamma s} ds.
\end{split}
\end{align}
An application of $(H1)$ gives
\begin{align}\label{c2}
\begin{split}
2 (u(s), f(u_s)) &\leq 2 (u(s), f(0)) + \| u(s) \|^2 + \| f(u_s) - f(0) \|^2 \\
&\leq (1 + \delta_1) \| u(s) \|^2 + L^2_f \int_{-\infty}^0 \| u(s+\theta) \|^2 \nu(d\theta) + \frac{1}{\delta_1} \| f(0) \|^2.
\end{split}
\end{align}
We also have for $\tau \geq 0$,
\begin{align}\label{c3}
\begin{split}
& \int_\tau^t \int_{-\infty}^0 e^{\gamma s} \| u(s+\theta) \|^2
\nu(d\theta) ds \\
&= \int_\tau^t e^{\gamma s} ds \left[\int_{-\infty}^{\tau-s} \| u(s+\theta) \|^2
\nu(d\theta) +  \int_{\tau-s}^0 \| u(s+\theta) \|^2
\nu(d\theta)\right] \\
&= \int_\tau^t e^{\gamma s} ds \int_{-\infty}^{\tau-s} \| u(s+\theta) \|^2
\nu(d\theta) + \int_{\tau}^te^{\gamma s}ds
 \int_{\tau-s}^0 \| u(s+\theta) \|^2 \nu(d\theta) \\
&= \int_\tau^t e^{\gamma s} ds \int_{-\infty}^{\tau-s} \| u(s+\theta) \|^2
\nu(d\theta) + \int_{\tau-t}^0
\nu(d\theta) \int^t_{\tau-\theta} e^{\gamma s} \| u(s+\theta) \|^2 ds \\
&\leq \int_\tau^t e^{\gamma s} ds \int_{-\infty}^{\tau-s} e^{-2r(s-\tau+\theta)} e^{2r(s-\tau+\theta)} \| u(s+\theta) \|^2
\nu(d\theta) \\
&\quad + \int_{-\infty}^0
\nu(d\theta) \int_\tau^t e^{\gamma(s-\theta)} \| u(s) \|^2 ds \\
&\leq \| u_\tau \|^2_r e^{2r\tau} \int_{\tau}^t e^{-(2r-\gamma)s} ds \int_{-\infty}^{\tau-s} e^{-2r\theta}
\nu(d\theta) + \int_{-\infty}^0 e^{-\gamma\theta}
\nu(d\theta) \int_\tau^t e^{\gamma s} \| u(s) \|^2 ds \\
&\leq \frac{1}{2r-\gamma} \| u_\tau \|^2_r e^{2r\tau} \left( e^{-(2r-\gamma)\tau} - e^{-(2r-\gamma)t} \right)
\nu^{(2r)} +
\nu^{(\gamma)} \int^t_{\tau} e^{\gamma s} \| u(s) \|^2 ds \\
&= \frac{1}{2r-\gamma} \| u_\tau \|^2_r \left( e^{\gamma \tau} - e^{\gamma t}e^{-2r(t-\tau)} \right)
\nu^{(2r)}+\nu^{(\gamma)}\int^t_{\tau}e^{\gamma s}\|u(s)\|^2ds.
\end{split}
\end{align}
By \eqref{c2} and \eqref{c3} ($\tau=0$), the fourth term on the right-hand side of \eqref{c1} admits the estimate
\begin{align}\label{c5}
\begin{split}
& 2\mathbb E \left( \int_0^t e^{\gamma s} (u(s), f(u_s)) ds \right) \\
&\leq (1+\delta_1) \mathbb E \left( \int_0^t e^{\gamma s} \| u(s) \|^2 ds \right) + L^2_f \nu^{(\gamma)}\mathbb E \left( \int_0^t e^{\gamma s} \| u(s) \|^2 ds \right) \\
&\quad + \frac{\| f(0) \|^2}{\delta_1} \int_0^t e^{\gamma s} ds + \frac{L^2_f }{2r-\gamma} \mathbb E(\|\xi \|_r^2)\nu^{(2r)}.
\end{split}
\end{align}
For the fifth term on the right-hand of \eqref{c1}, we have
\begin{align}
2\mathbb E  \left(\int_0^t e^{\gamma s} (u(s), g(\cdot)) ds\right) \leq \delta_2\mathbb E \left( \int_0^t e^{\gamma s} \| u(s) \|^2 ds \right) + \frac{\| g(\cdot) \|^2}{\delta_2} \int_0^t e^{\gamma s} ds.
\end{align}
For the last term on the right-hand side of \eqref{c1}, we have from $(H2)$
\begin{align}\label{c6}
&\varepsilon^2\sum^{\infty}_{k=1}\mathbb E \left( \int_0^t e^{\gamma s} \| \sigma_{1,k}
+\kappa\sigma_{2,k}(u(s)) \|^2 ds \right)\\
& \leq
4\|\kappa\|^2_{L^{\infty}}
\sum_{k=1}^{\infty}\gamma_k^2\mathbb E \left( \int_0^t e^{\gamma s} \| u(s) \|^2 ds \right)\nonumber
 + (2\sum_{k=1}^{\infty}\|\sigma_{1,k}\|^2
+
4\|\kappa\|^2
\sum_{k=1}^{\infty}\beta_k^2) \int_0^t e^{\gamma s} ds.
\end{align}
Combining estimates \eqref{c1}-\eqref{c4} with \eqref{c5}-\eqref{c6}, we find that for all $t \geq 0$,
\begin{align}
\begin{split}
& \mathbb E(e^{\gamma t} \| u(t) \|^2) + 2\mathbb E \left( \int_0^t e^{\gamma s} \| (-\Delta)^{\frac{\alpha}{2}} u(s) \|^2 ds \right) + 2\lambda_1 \mathbb E \left( \int_0^t e^{\gamma s} \| u(s) \|^p_p ds \right) \\
&+ (2\lambda - \gamma - 1 - L_f^2  \nu^{(\gamma)} - \delta_2 - \delta_1 - 4\|\kappa\|^2_{L^{\infty}}
\sum_{k=1}^{\infty}\gamma_k^2)\mathbb  E \left( \int_0^t e^{\gamma s} \| u(s) \|^2 ds \right) \\
&\leq \mathbb E(\| \xi(0) \|^2) + \frac{L^2_f}{2r-\gamma} \mathbb E(\| \xi \|_r^2 ) \nu^{(2r)}\\
&+ (2\sum_{k=1}^{\infty}\|\sigma_{1,k}\|^2
+
4\|\kappa\|^2
\sum_{k=1}^{\infty}\beta_k^2  + 2 \| \psi_1(\cdot)\|_1 +\frac{\| f(0) \|^2}{\delta_1} + \frac{\| g(\cdot) \|^2}{\delta_2}) \int_0^t e^{\gamma s} ds.
\end{split}
\end{align}
Then,
\begin{align}
\begin{split}
& \mathbb E(\| u(t) \|^2) + 2\mathbb E \left( \int_0^t e^{-\gamma (t-s)} \| (-\Delta)^{\frac{\alpha}{2}} u(s) \|^2 ds \right) + 2\lambda_1 \mathbb E \left( \int_0^t e^{-\gamma (t-s)} \| u(s) \|_p^p ds \right) \\
&+ (2\lambda - \gamma - 1 - L_f^2  \nu^{(\gamma)} - \delta_2 - \delta_1 - 4\|\kappa\|^2_{L^{\infty}}
\sum_{k=1}^{\infty}\gamma_k^2)\mathbb E \left( \int_0^t e^{-\gamma (t-s)} \| u(s) \|^2 ds \right) \\
&\leq c_1 \mathbb E \left(\| \xi \|_r^2\right) e^{-\gamma t} + c_2.
\end{split}
\end{align}
\end{proof}

 \subsection{Uniform estimates in $L^2(\Omega,\mathcal C_r)$}
 The following lemma provides an estimate for  the segment solution.

\begin{lem}\label{c21}
 Suppose \eqref{a3}-\eqref{b3} and $(H1)$-$(H3)$ hold. Then for any  $\xi \in L^2_{\mathcal F_0}(\Omega,C_r)$, there exists a positive constant $M_2$, independent of $\xi$ and $t$, such that for any $t \geq 0$,
\begin{align}
 \mathbb E(\| u_t(\xi) \|^2_r) \leq M_2 \mathbb E(\| \xi \|^2_r)e^{-\gamma t} (1+t) + M_2,
\end{align}
where $\gamma$ is the same as in Lemma \ref{c7}.
\end{lem}

\begin{proof} Note that $0<\gamma < 2r$, we have
\begin{align}\label{c13}
\begin{split}
\mathbb E(\| u_t (\xi)\|_r^2) &= \mathbb E \left( \left(\sup_{-\infty < \theta \leq 0} e^{r\theta} \| u(t+\theta) \|\right)^2 \right) \\
&\leq \mathbb E \left( \sup_{-\infty < \theta \leq -t} e^{2r\theta} \| u(t+\theta) \|^2 \right) + \mathbb E \left( \sup_{-t < \theta \leq 0} e^{\gamma \theta} \| u(t+\theta) \|^2 \right) \\
&= \mathbb E \left( \sup_{-\infty < \tau \leq 0} e^{2r(\tau-t)} \| u(\tau) \|^2 \right) + \mathbb E \left( \sup_{0< \tau \leq t} e^{\gamma(\tau-t)} \| u(\tau) \|^2 \right) \\
&= e^{-2rt} \mathbb E \left( \sup_{-\infty<\tau \leq 0} e^{2r\tau} \| u(\tau) \|^2 \right) + e^{-\gamma t} \mathbb E \left( \sup_{0<\tau \leq t} e^{\gamma\tau} \| u(\tau) \|^2 \right) \\
&\leq e^{-2rt} \mathbb E \left(\| \xi \|_r^2\right) + e^{-\gamma t}\mathbb E \left( \sup_{0< \tau \leq t} e^{\gamma \tau} \| u(\tau) \|^2 \right).
\end{split}
\end{align}
Applying the Ito's formula to $e^{\gamma t} \| u(t) \|^2$ yields
\begin{align}\label{c9}
\begin{split}
 \mathbb E &\left( \sup_{0 < \tau \leq t} e^{\gamma \tau} \| u(\tau) \|^2 \right) \leq \mathbb E \left(\| \xi(0) \|^2\right)\\
  &+ \mathbb E \left( \sup_{0< \tau \leq t} \int_0^\tau e^{\gamma \varsigma} (\gamma \| u(\varsigma) \|^2 + 2 (u(\varsigma), h(\cdot, u(\varsigma))) + 2 ( u(\varsigma), f(u_{\varsigma}) )) d\varsigma \right)
 \\
& + \mathbb E \left( \sup_{0 <\tau\leq t} \int_0^\tau e^{\gamma \varsigma}  2 \left(u(\varsigma), g(\cdot)\right)d\varsigma \right)\\
&+  \varepsilon^2\sum^{\infty}_{k=1}\mathbb E \left(\sup_{0 <\tau\leq t} \int_0^\tau e^{\gamma \varsigma}  \|  \sigma_{1,k}
+\kappa\sigma_{2,k}(u(\varsigma)) \|^2  d\varsigma \right) \\
&  + 2\varepsilon  \mathbb E\left( \sup_{0 < \tau \leq t}\sum^{\infty}_{k=1}  \int_0^\tau e^{\gamma \varsigma} ( u(\varsigma),  \sigma_{1,k}
+\kappa\sigma_{2,k}(u(\varsigma))) dW_k(\varsigma)  \right).
\end{split}
\end{align}
By \eqref{a3}
\begin{align}\label{c8}
2 (u(\varsigma), h(\cdot, u(\varsigma))) \leq -2\lambda_1 \| u(\varsigma) \|_p^p + 2 \| \psi_1(\cdot) \|_1.
\end{align}
It follows from \eqref{c5}-\eqref{c6} and \eqref{c8} that
\begin{align}
\begin{split}
&  \mathbb E \left( \sup_{0 < \tau\leq t} \int_0^\tau e^{\gamma \varsigma} \left(\gamma \| u(\varsigma) \|^2 + 2 ( u(\varsigma), h(\cdot, u(\varsigma))) + 2 ( u(\varsigma), f(u_{\varsigma}) )\right) d\varsigma \right) \\
&  + \mathbb E \left( \sup_{0 <\tau\leq t} \int_0^\tau e^{\gamma \varsigma}  2 \left(u(\varsigma), g(\cdot)\right)d\varsigma \right)\\
&+  \varepsilon^2\sum^{\infty}_{k=1}\mathbb E \left(\sup_{0 <\tau\leq t} \int_0^\tau e^{\gamma \varsigma}  \|  \sigma_{1,k}
+\kappa\sigma_{2,k}(u(\varsigma)) \|^2  d\varsigma \right) \\
& \leq \mathbb E \left(\int_0^t e^{\gamma \varsigma} \left( (\gamma + 1 + \delta_1 + \delta_2 + L^2_f \nu^{(\gamma)} + 4\|\kappa\|^2_{L^{\infty}}
\sum_{k=1}^{\infty}\gamma_k^2) \| u(\varsigma) \|^2 \right) d\varsigma\right)\\
& +  \int_0^t e^{\gamma \varsigma} \left( 2 \| \psi_1(\cdot) \|_1 + \frac{\| f(0) \|^2}{\delta_1} + \frac{\| g(\cdot) \|^2}{\delta_2} + 2\sum_{k=1}^{\infty}\|\sigma_{1,k}\|^2
+
4\|\kappa\|^2
\sum_{k=1}^{\infty}\beta_k^2 \right) d\varsigma \\
&  + \frac{L^2_f}{2r-\gamma} \mathbb E(\| \xi \|_r^2) \nu^{(2r)}\\
&\le(\gamma + 1 + \delta_1 + \delta_2 + L^2_f \nu^{(\gamma)} + 4\|\kappa\|^2_{L^{\infty}}
\sum_{k=1}^{\infty}\gamma_k^2)\mathbb E\left(\int_0^te^{\gamma \varsigma} \| u(\varsigma) \|^2d\varsigma\right)\\
&+\left( 2 \| \psi_1(\cdot) \|_1 + \frac{\| f(0) \|^2}{\delta_1} + \frac{\| g(\cdot) \|^2}{\delta_2} + 2\sum_{k=1}^{\infty}\|\sigma_{1,k}\|^2
+
4\|\kappa\|^2
\sum_{k=1}^{\infty}\beta_k^2  \right)\int_0^t e^{\gamma \varsigma} d\varsigma\\
&+\frac{L^2_f}{2r-\gamma} \mathbb E \left(\| \xi \|_r^2 \right)\nu^{(2r)}.
\end{split}
\end{align}
By Burkholder-Davis-Gundy (BDG) inequality, we get
\begin{align}\label{c10}
\begin{split}
& 2\varepsilon  \mathbb E\left( \sup_{0 < \tau \leq t}\sum^{\infty}_{k=1}  \int_0^\tau e^{\gamma \varsigma} ( u(\varsigma),  \sigma_{1,k}
+\kappa\sigma_{2,k}(u(\varsigma))) dW_k(\varsigma)  \right) \\
& \leq 12\mathbb E \left( \sum^{\infty}_{k=1}\int_0^t e^{2\gamma \varsigma} \| u(\varsigma) \|^2 \| \sigma_{1,k}
+\kappa\sigma_{2,k}(u(\varsigma)) \|^2 d\varsigma \right)^{\frac{1}{2}} \\
& \leq 12 \mathbb E\left( \left( \sup_{0 \leq\tau \leq t} e^{\gamma \tau} \| u(\tau) \|^2 \right)^{\frac{1}{2}} \left( \sum^{\infty}_{k=1}\int_0^t e^{\gamma \varsigma} \| \sigma_{1,k}
+\kappa\sigma_{2,k}(u(\varsigma)) \|^2 d\varsigma \right)^{\frac{1}{2}} \right)\\
& \leq \frac{1}{2}\mathbb E \left( \sup_{0<\tau \leq t} e^{\gamma \tau} \| u(\tau) \|^2 \right) + 72\sum^{\infty}_{k=1} \mathbb E\left(\int_0^t e^{\gamma \varsigma} \|\sigma_{1,k}
+\kappa\sigma_{2,k}(u(\varsigma))\|^2 d\varsigma\right)\\
&\le \frac{1}{2}\mathbb E \left( \sup_{0<\tau \leq t} e^{\gamma \tau} \| u(\tau) \|^2 \right) + 288\|\kappa\|^2_{L^{\infty}}
\sum_{k=1}^{\infty}\gamma_k^2\mathbb E \left( \int^t_0e^{\gamma \varsigma} \|u(\varsigma)\|^2d\varsigma\right)\\
&+72(2\sum_{k=1}^{\infty}\|\sigma_{1,k}\|^2
+
4\|\kappa\|^2
\sum_{k=1}^{\infty}\beta_k^2)\int^t_0e^{\gamma\varsigma}d\varsigma.
\end{split}
\end{align}
It follows from \eqref{c9}-\eqref{c10} that
\begin{align}\label{c11}
\mathbb E \left( \sup_{0< \tau \leq t} e^{\gamma \tau} \| u(\tau) \|^2 \right) &\leq c_1 \mathbb E(\| \xi \|_r^2) + c_2 \int_0^t e^{\gamma \varsigma} \mathbb E \| u(\varsigma) \|^2 d\varsigma+ c_3 \int_0^t e^{\gamma \varsigma} d\varsigma.
\end{align}
By Lemma \ref{c7} combined with \eqref{c11}, we obtain
\begin{align}
\begin{split}
\mathbb E \left( \sup_{0<\tau \leq t} e^{\gamma \varsigma} \| u(\tau) \|^2 \right) &\leq c_1 \mathbb E(\| \xi \|_r^2) + c_4 \int_0^t e^{\gamma \varsigma} \left( \mathbb E(\| \xi \|_r^2) e^{-\gamma \varsigma} + 1 \right) d\varsigma + c_3\int^t_0e^{\gamma \varsigma}d\varsigma\\
&\leq c_1 \mathbb E(\| \xi \|_r^2)  + c_4 \mathbb E(\| \xi \|_r^2) t + c_5 (e^{\gamma t} - 1).
\end{split}
\end{align}
Then
\begin{align}\label{c12}
e^{-\gamma t}\mathbb  E \left( \sup_{0< \tau \leq t} e^{\gamma \tau} \| u(\tau) \|^2 \right) \leq c_1 \mathbb E(\| \xi \|_r^2) e^{-\gamma t} + c_4\mathbb E(\| \xi \|_r^2) e^{-\gamma t} t + c_5 (1 - e^{-\gamma t}).
\end{align}
Substituting \eqref{c12} into \eqref{c13}, we obtain
\begin{align}
\mathbb E \left( \| u_t(\xi) \|^2_r \right) \leq c_6 \mathbb E(\| \xi \|_r^2) e^{-\gamma t} + c_4\mathbb E(\| \xi \|_r^2) e^{-\gamma t} t + c_5 (1 - e^{-\gamma t}).
\end{align}
\end{proof}

\subsection{Uniform estimates in $L^2(\Omega,V)$}
In what follows, we establish the uniform estimates of solutions of \eqref{a1}-\eqref{a2} in $L^2(\Omega
, V)$. To this end, we further assume that the function $\sigma_{1,k}\in V$ for each $k \in N$, and there exists
a constant $C>0$ such that
\begin{align}\label{c49}
\sum^{\infty}_{k=1}\| \sigma_{1,k}\|^2_V<\infty.
\end{align}
In addition, we assume that the function $\kappa \in V$, and there exists a constant $C > 0$ such that
\begin{align}\label{c50}
|\nabla \kappa|<C, \quad \forall x\in\mathbb R^n.
\end{align}
\begin{lem}\label{c26}
 Suppose \eqref{a3}-\eqref{b3} and $(H1)$-$(H3)$ hold. Then for every $\xi \in L^2_{\mathcal F_0}(\Omega,\mathcal H_r)$ and $j \in \mathbb{N}$, the solution $u$ of \eqref{a1}-\eqref{a2} satisfies for all $t \geq 0$,
\begin{align}
\mathbb E \left( \sup_{-j \leq \varsigma \leq 0} \| u(t+\varsigma) \|_V^2 \right) \leq M_3,
\end{align}
where $M_3$ is a positive constant depending on $\xi$ and $j$, but independent of $\varepsilon$.
\end{lem}
\begin{proof}We first consider the case where $0 \leq t \leq j+1$. By Ito's formula, we get for $\varsigma \in [-t, 0]$,
\begin{align}\label{c14}
\begin{split}
& \|(-\Delta)^{\frac{\alpha}{2}} u(t+\varsigma) \|^2 + 2 \int_0^{t+\varsigma} \| (-\Delta)^{\alpha} u(s) \|^2 ds+2\lambda\int^{t+\varsigma}_0\| (-\Delta)^{\frac{\alpha}{2}} u(s) \|^2ds \\
& \quad = \| (-\Delta)^{\frac{\alpha}{2}}\xi(0) \|^2 + 2 \int_0^{t+\varsigma} ( h(\cdot, u(s)),(-\Delta)^{\alpha}u(s)) ds \\
& \qquad + 2 \int_0^{t+\varsigma} ( f(u_s), (-\Delta)^{\alpha} u(s)) ds  \\
& \qquad + 2 \int_0^{t+\varsigma} (g(\cdot), (-\Delta)^{\alpha} u(s)) ds + \varepsilon^2 \sum^{\infty}_{k=1}\int_0^{t+\varsigma} \|  (-\Delta)^{\frac{\alpha}{2}}(\sigma_{1,k}
+\kappa\sigma_{2,k}(u(s))) \|^2 ds \\
& \qquad + 2 \varepsilon\sum^{\infty}_{k=1} \int_0^{t+\varsigma} ( (-\Delta)^{\frac{\alpha}{2}} u(s), (-\Delta)^{\frac{\alpha}{2}} (\sigma_{1,k}
+\kappa\sigma_{2,k}(u(s))))  dW_k(s).
\end{split}
\end{align}
We begin estimating the second term on the right-hand side of \eqref{c14}. In view of \eqref{a4}-\eqref{a6}, it follows that
\begin{align}
\begin{split}
&2 \int_0^{t+\varsigma} ( h(\cdot, u(s)),(-\Delta)^{\alpha}u(s)) ds=2\int_0^{t+\varsigma} ( (-\Delta)^{\frac{\alpha}{2}} h(\cdot, u(s)),(-\Delta)^{\frac{\alpha}{2}}u(s)) ds   \\
& \le C(n,\alpha)\int_0^{t+\varsigma}\int_{\mathbb R^n} \int_{\mathbb R^n}\frac{|h(x,u(x,s))-h(y,u(y,s))||u(x,s)-u(y,s)|}{|x-y|^{n+2\alpha}}dxdyds\\
&  \leq\frac{C(n,\alpha)}{2}\int_0^{t+\varsigma}\int_{\mathbb R^n} \int_{\mathbb R^n}\frac{|u(x,s)-u(y,s)|^2}{|x-y|^{n+2\alpha}}dxdyds\\
&+\frac{C(n,\alpha)}{2}\int_0^{t+\varsigma}\int_{\mathbb R^n} \int_{\mathbb R^n}\frac{|\psi_5(x)-\psi_5(y)|^2}{|x-y|^{n+2\alpha}}dxdyds\\
&+ 2 \|\psi_4(\cdot)\|\int_0^{t+\varsigma}\|( -\Delta)^{\frac{\alpha}{2}}  u(s)\|^2ds\\
&=(2\|\psi_4(\cdot)\|_{L^{\infty}(\mathbb R^n)}+1)\int_0^{t+\varsigma}\|( -\Delta)^{\frac{\alpha}{2}}  u(s)\|^2ds+\|( -\Delta)^{\frac{\alpha}{2}}  \psi_5(\cdot)\|^2(t+\varsigma)
\end{split}
\end{align}
By $(H1)$ and \eqref{c3} with $\tau=0$ and $\gamma=0$
\begin{align}
\begin{split}
& 2 \int_0^{t+\varsigma} ( f(u_s),( -\Delta)^{\alpha} u(s)) ds \leq  \int_0^{t+\varsigma} \| (-\Delta)^{\alpha} u(s) \|^2 ds\\
&+ 2L_f^2 \int_0^{t+\varsigma}\int^0_{-\infty} \| u(s+\theta) \|^2\nu(d\theta)ds  + 2 \| f(0) \|^2 (t+\varsigma) \\
& \quad \leq  \int_0^{t+\varsigma} \| ( -\Delta)^{\alpha} u(s) \|^2 ds + 2 L_f^2 \frac{1}{2r} \| \xi \|_{r}^2 (1 - e^{-2r(t+\varsigma)}) \nu^{(2r)} \\
& \quad + 2L_f^2  \int_0^{t+\varsigma} \| u(s) \|^2 ds + 2 \| f(0) \|^2 (t+\varsigma).
\end{split}
\end{align}
On the other hand, the fourth term on the right-hand side of \eqref{c14} is bounded by
\begin{align}
2 \int_0^{t+\varsigma} ( g(\cdot), (-\Delta)^{\alpha} u(s)) ds \leq  \int_0^{t+\varsigma} \| (-\Delta)^{\alpha} u(s) \|^2 ds +  \| g(\cdot) \|^2 (t+\varsigma).
\end{align}
Applying the BDG inequality leads to
\begin{align}\label{c15}
\begin{split}
& 2\mathbb E \left( \sup_{-t\leq\varsigma \leq 0} \left| \sum^{\infty}_{k=1}\int_0^{t+\varsigma} ( (-\Delta)^{\frac{\alpha}{2}} u(s), (-\Delta)^{\frac{\alpha}{2}}(\sigma_{1,k}
+\kappa\sigma_{2,k}(u(s)))) dW_k(s) \right| \right) \\
& \leq c_1\mathbb E\left( \sum^{\infty}_{k=1}\int_0^t \| (-\Delta)^{\frac{\alpha}{2}} u(s) \|^2 \| (-\Delta)^{\frac{\alpha}{2}}(\sigma_{1,k}
+\kappa\sigma_{2,k}(u(s))) \|^2 ds \right)^{\frac{1}{2}} \\
& \leq c_1\mathbb E \left( \sup_{0 \leq s \leq t} \|(-\Delta)^{\frac{\alpha}{2}} u(s) \|^2 \int_0^t \sum^{\infty}_{k=1}\| (-\Delta)^{\frac{\alpha}{2}}(\sigma_{1,k}
+\kappa\sigma_{2,k}(u(s)))  \|^2 ds \right)^{\frac{1}{2}} \\
& \leq \frac{1}{2}\mathbb E \left( \sup_{-t \leq \varsigma \leq 0} \|(-\Delta)^{\frac{\alpha}{2}} u(t+\varsigma) \|^2 \right) \\
&+ 2c^2_1 \mathbb E \left(\sum^{\infty}_{k=1}\int_0^t \|(-\Delta)^{\frac{\alpha}{2}} (\sigma_{1,k}
+\kappa\sigma_{2,k}(u(s))) \|^2 ds \right) \\
& \leq \frac{1}{2}\mathbb E \left( \sup_{-t \leq \varsigma \leq 0} \| (-\Delta)^{\frac{\alpha}{2}} u(t+\varsigma) \|^2 \right) + 4c^2_1 \mathbb E\left(\sum^{\infty}_{k=1}\int_0^t \| (-\Delta)^{\frac{\alpha}{2}} (\kappa\sigma_{2,k}(u(s))) \|^2 ds\right) \\
& \quad + 4c^2_1  \sum_{k=1}^{\infty} \| (-\Delta)^{\frac{\alpha}{2}}\sigma_{1,k}\|^2 t.
\end{split}
\end{align}
For the second term on the right-hand side of \eqref{c15}, we have
\begin{align}\label{c52}
\begin{split}
&\mathbb E\left(\int_0^{t}\| (-\Delta)^{\frac{\alpha}{2}} (\kappa\sigma_{2,k}(u(s)))\|^2 ds\right)\\
&\le C(n,\alpha) \mathbb E\left(\int_0^{t}\int_{\mathbb R^n}\int_{\mathbb R^n}\frac{|\kappa(x)-\kappa(y)|^2|\sigma_{2,k}(u(s,x))|^2}{|x-y|^{n+2\alpha}}dxdyds\right)\\
&+C(n,\alpha)\mathbb E\left( \int_0^{t}\int_{\mathbb R^n}\int_{\mathbb R^n}\frac{|\kappa(y)|^2|\sigma_{2,k}(u(s,x))-\sigma_{2,k}(u(s,y))|^2}{|x-y|^{n+2\alpha}}dxdyds\right)
\end{split}
\end{align}
By \eqref{c50} and \cite{W19} we have
\begin{align}\label{c51}
\begin{split}
&\int_{\mathbb R^n}\frac{|\kappa(x)-\kappa(y)|^2}{|x-y|^{n+2\alpha}}dy\\
&\le(C^2+4\|\kappa\|^2_{L^{\infty}(\mathbb R^n)})\left(\int_{|z|\le1}\frac{1}{|z|^{n+2\alpha-2}}dz+\int_{|z|\ge1}\frac{1}{|z|^{n+2\alpha}}dz\right):=c_2<+\infty.
\end{split}
\end{align}
By \eqref{b6} and \eqref{c51}, for the first term on the right-hand side of \eqref{c52}, we have
\begin{align}
\begin{split}
&C(n,\alpha) \mathbb E\left(\int_0^{t}\int_{\mathbb R^n}\int_{\mathbb R^n}\frac{|\kappa(x)-\kappa(y)|^2|\sigma_{2,k}(u(s,x))|^2}{|x-y|^{n+2\alpha}}dxdyds\right)\\
&\le2\beta_k^2\|(-\Delta)^{\frac{\alpha}{2}}\kappa\|^2t\\
&+2C(n,\alpha)\gamma_k^2\mathbb E\left(\int_0^{t}\int_{\mathbb R^n}|u(s,x)|^2\left(\int_{\mathbb R^n}\frac{|\kappa(x)-\kappa(y)|^2}{|x-y|^{n+2\alpha}}dy\right)dxds\right)\\
&\le2\beta_k^2\|(-\Delta)^{\frac{\alpha}{2}}\kappa\|^2t+2c_2C(n,\alpha)\gamma^2_k\mathbb E\left(\int_0^{t}\|u(s)\|^2ds\right).
\end{split}
\end{align}
By \eqref{b5}, for the second term on the right-hand side of \eqref{c52}, we have
\begin{align}\label{c53}
\begin{split}
&C(n,\alpha)\mathbb E\left( \int_0^{t}\int_{\mathbb R^n}\int_{\mathbb R^n}\frac{|\kappa(y)|^2|\sigma_{2,k}(u(s,x))-\sigma_{2,k}(u(s,y))|^2}{|x-y|^{n+2\alpha}}dxdyds\right)\\
&\le2\alpha_k^2 \|\kappa\|^2_{L^{\infty}(\mathbb R^n)}\mathbb E\left(\int_0^{t}\|(-\Delta)^{\frac{\alpha}{2}}u(s)\|^2ds\right).
\end{split}
\end{align}
It follows from \eqref{b3} and \eqref{c52}-\eqref{c53}, we get
\begin{align}\label{c54}
\begin{split}
&\mathbb E\left(\sum^{\infty}_{k=1}\int_0^{t}\| (-\Delta)^{\frac{\alpha}{2}} (\kappa\sigma_{2,k}(u(s)))\|^2 ds\right)\\
&\le 2\sum^{\infty}_{k=1}\beta_k^2\|(-\Delta)^{\frac{\alpha}{2}}\kappa\|^2t +2c_2C(n,\alpha)\sum^{\infty}_{k=1}\gamma^2_k\mathbb E\left(\int_0^{t}\|u(s)\|^2ds\right)\\
&+\frac{\lambda}{4}\mathbb E\left(\int_0^{t}\|(-\Delta)^{\frac{\alpha}{2}}u(s)\|^2ds\right).
\end{split}
\end{align}
By \eqref{c54}, we  have
\begin{align}\label{c55}
\begin{split}
&2\mathbb E \left( \sup_{-t\leq\varsigma \leq 0} \left| \sum^{\infty}_{k=1}\int_0^{t+\varsigma} ( (-\Delta)^{\frac{\alpha}{2}} u(s), (-\Delta)^{\frac{\alpha}{2}}(\sigma_{1,k}
+\kappa\sigma_{2,k}(u(s)))) dW_k(s) \right| \right) \\
&\le  8c_1^2\sum^{\infty}_{k=1}\beta_k^2\|(-\Delta)^{\frac{\alpha}{2}}\kappa\|^2t + 8c_1^2c_2C(n,\alpha)\sum^{\infty}_{k=1}\gamma^2_k\mathbb E\left(\int_0^{t}\|u(s)\|^2ds\right)\\
&+ c_1^2\lambda\mathbb E\left(\int_0^{t}\|(-\Delta)^{\frac{\alpha}{2}}u(s)\|^2ds\right)+\frac{1}{2}\mathbb E \left( \sup_{-t \leq \varsigma \leq 0} \| (-\Delta)^{\frac{\alpha}{2}} u(t+\varsigma) \|^2 \right)\\
&+ 4c^2_1  \sum_{k=1}^{\infty} \| (-\Delta)^{\frac{\alpha}{2}}\sigma_{1,k}\|^2 t.
\end{split}
\end{align}
It follows from \eqref{c54}, we get
\begin{align}\label{c56}
\begin{split}
&\varepsilon^2 \mathbb E\left(\sum^{\infty}_{k=1}\int_0^{t+\varsigma} \|  (-\Delta)^{\frac{\alpha}{2}}(\sigma_{1,k}
+\kappa\sigma_{2,k}(u(s))) \|^2 ds\right)\\
&\le2t \sum^{\infty}_{k=1}\|(-\Delta)^{\frac{\alpha}{2}}\sigma_{1,k}\|^2\\
&+4\sum^{\infty}_{k=1}\beta_k^2\|(-\Delta)^{\frac{\alpha}{2}}\kappa\|^2t +4c_2C(n,\alpha)\sum^{\infty}_{k=1}\gamma^2_k\mathbb E\left(\int_0^{t}\|u(s)\|^2ds\right)\\
&+\frac{\lambda}{2}\mathbb E\left(\int_0^{t}\|(-\Delta)^{\frac{\alpha}{2}}u(s)\|^2ds\right).
\end{split}
\end{align}
By \eqref{c14}-\eqref{c56} we get
\begin{align}\label{c16}
\begin{split}
& \mathbb E\left(  \sup_{-t \leq \varsigma \leq 0} \| (-\Delta)^{\frac{\alpha}{2}} u(t+\varsigma) \|^2\right) \\
& \leq 2L_f^2 \frac{1}{r}\mathbb E( \| \xi \|^2_{\mathcal H_r}) \nu^{{(2r)}} + 2\mathbb E \left( \| (-\Delta)^{\frac{\alpha}{2}} \xi(0) \|^2 \right)\\
&+2(2L_f^2+(8c_1^2+4)c_2C(n,\alpha)\sum^{\infty}_{k=1}\gamma^2_k)\mathbb E\left(\int_0^{t}\|u(s)\|^2ds\right) \\
& + 2(2\|\psi_4(\cdot)\|_{L^{\infty}(\mathbb R^n)}+2+c_1^2\lambda+\frac{\lambda}{2}) \int_0^t \mathbb E \left( \|(-\Delta)^{\frac{\alpha}{2}}u(s) \|^2\right) ds \\
& + 2\left(2\| f(0) \|^2 + \| g(\cdot) \|^2+(8c_1^2+4)\sum^{\infty}_{k=1}\beta_k^2\|(-\Delta)^{\frac{\alpha}{2}}\kappa\|^2 +\|( -\Delta)^{\frac{\alpha}{2}}  \psi_5(\cdot)\|^2\right)t\\
& + 2(4c^2_1+2)  \sum_{k=1}^{\infty} \| (-\Delta)^{\frac{\alpha}{2}}\sigma_{1,k}\|^2 t \\
& \leq 2L_f^2 \frac{1}{r}\mathbb E( \| \xi \|^2_{\mathcal H_r}) \nu^{{(2r)}} + 2\mathbb E \left( \| (-\Delta)^{\frac{\alpha}{2}} \xi(0) \|^2 \right)\\
&+2(2L_f^2+(8c_1^2+4)c_2C(n,\alpha)\sum^{\infty}_{k=1}\gamma^2_k)\mathbb E\left(\int_0^{t}\|u(s)\|^2ds\right)  \\
&+ 2(2\|\psi_4(\cdot)\|_{L^{\infty}(\mathbb R^n)}+2+c_1^2\lambda+\frac{\lambda}{2}) \int_0^t \mathbb E \left( \|(-\Delta)^{\frac{\alpha}{2}}u(s) \|^2\right) ds \\
& +2\left(2\| f(0) \|^2 + \| g(\cdot) \|^2+(8c_1^2+4)\sum^{\infty}_{k=1}\beta_k^2\|(-\Delta)^{\frac{\alpha}{2}}\kappa\|^2+\|( -\Delta)^{\frac{\alpha}{2}}  \psi_5(\cdot)\|^2 \right)(j+1)
\\
&+ 2(4c^2_1+2)  \sum_{k=1}^{\infty} \| (-\Delta)^{\frac{\alpha}{2}}\sigma_{1,k}\|^2 (j+1).
\end{split}
\end{align}
Notice that for $0 \leq t \leq j+1$
\begin{align}\label{c17}
\int_0^t \mathbb E(\| u(s) \|_V^2) ds \leq e^{\gamma(j+1)} \int_0^t e^{\gamma(s-t)} \mathbb E(\| u(s) \|_V^2) ds.
\end{align}
It follows from Lemma \ref{c7}, \eqref{c16} and \eqref{c17} that for $0 \leq t \leq j+1$
\begin{align}\label{c22}
\begin{split}
& \mathbb{E} \left( \sup_{-j \leq \varsigma \leq 0} \| (-\Delta)^{\frac{\alpha}{2}} u(t+ \varsigma) \|^2 \right)\\
 &\leq \mathbb{E} \left( \sup_{-t \leq  \varsigma \leq 0} \| (-\Delta)^{\frac{\alpha}{2}} u(t+ \varsigma) \|^2 + \sup_{-j \leq  \varsigma \leq 0} \| (-\Delta)^{\frac{\alpha}{2}}\xi( \varsigma) \|^2 \right) \\
& \leq \mathbb{E} \left( \sup_{-t \leq  \varsigma \leq 0} \|(-\Delta)^{\frac{\alpha}{2}} u(t+ \varsigma) \|^2 \right) + \mathbb{E} \left( \sup_{-j \leq  \varsigma \leq 0} \| (-\Delta)^{\frac{\alpha}{2}} \xi( \varsigma) \|^2 \right) \\
&\leq \mathbb{E} \left( \sup_{-t \leq  \varsigma \leq 0} \|(-\Delta)^{\frac{\alpha}{2}} u(t+ \varsigma) \|^2 \right) + e^{2rj}\mathbb{E} \left( \sup_{-j \leq  \varsigma \leq 0}e^{2r\varsigma}  \| (-\Delta)^{\frac{\alpha}{2}}\xi( \varsigma) \|^2 \right) \\
& \leq C_j\left(1+ \mathbb{E} \left( \| \xi \|_{\mathcal H_r}^2 \right)\right).
\end{split}
\end{align}
We now consider the case where $t > j+1$. From a proof process similar to \eqref{c16}, we obtain for $\tau \in [t-j-1, t-j)$,
\begin{align*}
& \mathbb{E} \left( \sup_{-j \leq \varsigma \leq 0} \| (-\Delta)^{\frac{\alpha}{2}} u(t+\varsigma) \|^2 \right) \\
& \leq 2L_f^2 r^{-1}\nu^{(2r)} \mathbb{E} \left( \| u_\tau \|_r^2 \right) \\
&+ 2 \mathbb{E} \left( \| (-\Delta)^{\frac{\alpha}{2}} u(\tau) \|^2 \right)+ 2(2L_f^2+(8c_1^2+4)c_2C(n,\alpha)\sum^{\infty}_{k=1}\gamma^2_k)\mathbb E\left(\int_\tau^{t}\|u(s)\|^2ds\right)  \\
& + 2(2\|\psi_4(\cdot)\|_{L^{\infty}(\mathbb R^n)}+2+c_1^2\lambda+\frac{\lambda}{2}) \int_\tau^t \mathbb E \left( \|(-\Delta)^{\frac{\alpha}{2}}u(s) \|^2\right) ds \\
&+2(2\| f(0) \|^2 + \| g(\cdot) \|^2+(8c_1^2+4)\sum^{\infty}_{k=1}\beta_k^2\|(-\Delta)^{\frac{\alpha}{2}}\kappa\|^2 +\|( -\Delta)^{\frac{\alpha}{2}}  \psi_5(\cdot)\|^2
\\
&+ (4c^2_1+2)  \sum_{k=1}^{\infty} \| (-\Delta)^{\frac{\alpha}{2}}\sigma_{1,k}\|^2 )(j+1)  \\
& \leq 2L_f^2r^{-1} \nu^{(2r)}e^{2r}\mathbb{E} \left( \| u_{t-j} \|_r^2 \right) + 2 \mathbb{E} \left( \| (-\Delta)^{\frac{\alpha}{2}} u(\tau) \|^2 \right)\\
&+2(2L_f^2+(8c_1^2+4)c_2C(n,\alpha)\sum^{\infty}_{k=1}\gamma^2_k)  \int_{t-j-1}^t \mathbb{E} \left( \| u(s) \|^2 \right) ds    \\
&+ 2(2\|\psi_4(\cdot)\|_{L^{\infty}(\mathbb R^n)}+2+c_1^2\lambda+\frac{\lambda}{2}) \int_{t-j-1}^t \mathbb E \left( \|(-\Delta)^{\frac{\alpha}{2}}u(s) \|^2\right) ds
\\
&+2(2\| f(0) \|^2 + \| g(\cdot) \|^2+(8c_1^2+4)\sum^{\infty}_{k=1}\beta_k^2\|(-\Delta)^{\frac{\alpha}{2}}\kappa\|^2 +\|( -\Delta)^{\frac{\alpha}{2}}  \psi_5(\cdot)\|^2
\\
&+ (4c^2_1+2)  \sum_{k=1}^{\infty} \| (-\Delta)^{\frac{\alpha}{2}}\sigma_{1,k}\|^2 )(j+1),
\end{align*}
where we use the following inequality for $\tau \in [t-j-1, t-j)$:
\begin{align*}
\| u_\tau \|_r^2 &= \sup_{-\infty < s \leq 0} e^{2rs} \| u(\tau+s) \|^2 = \sup_{-\infty < s \leq 0} e^{2rs} \| u(t-j+s + (\tau-(t-j))) \|^2 \\
&= \sup_{-\infty < s \leq 0} e^{-2r(\tau-(t-j)))} e^{2r(s+(\tau-(t-j)))} \| u(t-j+s + (\tau-(t-j))) \|^2 \\
& \leq e^{2r} \sup_{-\infty<\theta \leq\tau-(t-j) } e^{2r\theta} \| u(t-j+\theta) \|^2\\
&\leq e^{2r} \sup_{-\infty<\theta \leq0 } e^{2r\theta} \| u(t-j+\theta) \|^2=e^{2r} \|u_{t-j}\|^2_r.
\end{align*}
Now integrating the above with respect to $\tau$ over $(t-j-1, t-j)$, we find that
\begin{align}\label{c19}
\begin{split}
&\mathbb{E} \left( \sup_{-j \leq \varsigma\leq 0} \| (-\Delta)^{\frac{\alpha}{2}}u(t+\varsigma) \|^2 \right) \leq 2L_f^2 r^{-1}\nu^{(2r)} e^{2r} \mathbb{E} \left( \| u_{t-j} \|_r^2 \right) \\
&+ 2(2L_f^2+(8c_1^2+4)c_2C(n,\alpha)\sum^{\infty}_{k=1}\gamma^2_k)  \int_{t-j-1}^t \mathbb{E} \left( \| u(s) \|^2 \right) ds\\
& + 2(2\|\psi_4(\cdot)\|_{L^{\infty}(\mathbb R^n)}+3+c_1^2\lambda+\frac{\lambda}{2}) \int_{t-j-1}^t \mathbb E \left( \|(-\Delta)^{\frac{\alpha}{2}}u(s) \|^2\right) ds \\
&+ 2(2\| f(0) \|^2 + \| g(\cdot) \|^2+(8c_1^2+4)\sum^{\infty}_{k=1}\beta_k^2\|(-\Delta)^{\frac{\alpha}{2}}\kappa\|^2 +\|( -\Delta)^{\frac{\alpha}{2}}  \psi_5(\cdot)\|^2 \\
&+ (4c^2_1+2)  \sum_{k=1}^{\infty} \| (-\Delta)^{\frac{\alpha}{2}}\sigma_{1,k}\|^2 )(j+1).
\end{split}
\end{align}
We also have for $t > j+1$,
\begin{align}\label{c20}
\begin{split}
e^{-\gamma(j+1)} &\int_{t-j-1}^t \mathbb{E} \left( \| u(s) \|_V^2 \right) ds \leq \int_{t-j-1}^t e^{\gamma(s-t)} \mathbb{E} \left( \| u(s) \|_V^2 \right) ds\\
&\leq \int_0^t e^{\gamma(s-t)} \mathbb{E} \left( \| u(s) \|_V^2 \right) ds
\end{split}
\end{align}
By \eqref{c18}, \eqref{c19}, \eqref{c20} and Lemma \ref{c21}, we find that there exists $c_4 = c_4(\xi,j)$ such that for all $t > j+1$
\begin{equation}\label{c23}
\mathbb{E} \left( \sup_{-j \leq \varsigma \leq 0} \| (-\Delta)^{\frac{\alpha}{2}} u(t+\varsigma) \|^2 \right) \leq c_4.
\end{equation}
Combining \eqref{c22} and \eqref{c23}, we can see that for $\xi \in L^2_{\mathcal F_0}(\Omega,\mathcal H_r)$ and $t \ge0$,
\begin{equation}
\mathbb{E} \left( \sup_{-j \leq \varsigma \leq 0} \| (-\Delta)^{\frac{\alpha}{2}} u(t+\varsigma) \|^2 \right) \leq c_5
\end{equation}
where $c_5$ is a positive constant depending on $\xi$ and $j$, but independent of $\varepsilon$. This together with Lemma \ref{c21} completes the proof.
\end{proof}

Similar to Theorem 6.5 in \cite{DZ92}, the solution of \eqref{a1}-\eqref{a2} can be expressed as
\begin{align}
\begin{split}
u(t) &= e^{-A^{\alpha}t} \xi(0) + \int_0^t e^{-A^{\alpha}(t-s)} \left( h(\cdot, u(s)) + f(u_s) + g(\cdot) \right) ds\\
&+ \varepsilon\sum^{\infty}_{k=1}\int_0^t e^{-A^{\alpha}(t-s)}(\sigma_{1,k}+\kappa\sigma_{2,k}(u(s)))dW_k(s)
-\lambda\int^t_{0}e^{-A^{\alpha}(t-s)}u(s)ds.
\end{split}
\end{align}
This means that for $t>\tau\geq 0$
\begin{align}\label{c31}
\begin{split}
u(t) &= e^{-A^{\alpha}(t-\tau)} u(\tau) + \int_\tau^t e^{-A^{\alpha}(t-s)} (h(\cdot, u(s)) + f(u_s) + g(\cdot)) ds
\\&+ \varepsilon\sum^{\infty}_{k=1}\int_\tau^t e^{-A^{\alpha}(t-s)} (\sigma_{1,k}+\kappa\sigma_{2,k}(u(s))) dW_k(s)
-\lambda\int^t_{\tau}e^{-A^{\alpha}(t-s)}u(s)ds.
\end{split}
\end{align}

 \subsection{Equicontinuity in Probability}

\begin{rem}\label{c57}
Since $2 \leq p \leq \frac{2n-2\alpha}{n-2\alpha}$
for $n>2\alpha$, we have the embedding
$H^\alpha(\mathbb R^n) \hookrightarrow L^{2p-2}(\mathbb R^n)$,
which will be used for proving the tightness of the distributions of a family of solutions.
\end{rem}

\begin{lem}\label{c48} Suppose \eqref{a3}-\eqref{a4} and $(H1)$-$(H3)$ hold. If $\xi \in L^2_{\mathcal F_0}(\Omega,\mathcal H_r)$, then for any $j \in \mathbb{N}$ and $\delta_1, \delta_2 > 0$, there exists $0 < \eta =\eta (\delta_1, \delta_2, \xi, j) < j$, independent of $\varepsilon$, such that
\begin{align}\label{c39}
P \left\{ \sup_{t_2 -t_1\le \eta,  t - j \leq t_1\le t_2 \le t} \| u(t_2, \xi) - u(t_1, \xi) \| \geq \delta_1 \right\} \leq \delta_2
\end{align}
\end{lem}
\begin{proof}For any $\varsigma\in [0, j]$, we have $0 < \gamma < 2r$,
\begin{align}\label{c24}
\begin{split}
\| u_{t+\varsigma} \|_r^2 &= \left(\sup_{-\infty < \theta \leq 0} e^{r\theta} \| u(t+\varsigma+\theta) \|\right)^2 \\
&\leq \sup_{-\infty < \theta \leq -(t+\varsigma)} e^{2r\theta} \| u(t+\varsigma+\theta) \|^2 + \sup_{-(t+\varsigma) < \theta \leq 0} e^{\gamma\theta} \| u(t+\varsigma+\theta) \|^2 \\
&= \sup_{-\infty < \theta \leq 0} e^{-2r(t+\varsigma-\theta)} \| u(\theta) \|^2 + \sup_{0 < \theta \leq t+\varsigma} e^{\gamma(-(t+\varsigma)+\theta)} \| u(\theta) \|^2 \\
&= e^{-2r(t+\varsigma)} \sup_{-\infty < \theta \leq 0} e^{2r\theta} \| u(\theta) \|^2 + e^{-\gamma(t+\varsigma)} \sup_{0 < \theta \leq t+\varsigma} e^{\gamma\theta} \| u(\theta) \|^2 \\
&\leq  e^{-2r(t+\varsigma)} \sup_{-\infty < \theta \leq 0} e^{2r\theta} \| u(\theta) \|^2 + e^{-\gamma(t+\varsigma)} \sup_{0 < \theta \leq t}e^{\gamma\theta} \| u(\theta) \|^2
\\
&+e^{-\gamma(t+\varsigma)} \sup_{t < \theta \leq t+\varsigma}e^{\gamma\theta} \| u(\theta) \|^2\\
&\leq  e^{-2rt} \sup_{-\infty < \theta \leq 0} e^{2r\theta} \| u(\theta) \|^2 + e^{-\gamma t} \sup_{0 < \theta \leq t}e^{\gamma\theta} \| u(\theta) \|^2
+ \sup_{t < \theta \leq t+j}\| u(\theta) \|^2.
\end{split}
\end{align}
An application of \eqref{c12} shows that for every $\xi \in L^2_{\mathcal F_0}(\Omega,\mathcal H_r)$, one can find a positive constant $c_1 = c_1(\xi)$ such that for any $t \geq 0$,
\begin{equation}
\mathbb{E} \left( e^{-2rt} \sup_{-\infty < \theta \leq 0} e^{2r\theta} \| u(\theta) \|^2 + e^{-\gamma t} \sup_{0 \le \theta \leq t} e^{\gamma\theta} \| u(\theta) \|^2 \right) \leq c_1.
\end{equation}
By Chebyshev's inequality for any $\delta_2 > 0$ and $\xi \in L^2_{\mathcal F_0}(\Omega,\mathcal H_r)$ there exist $c_2 = c_2(\xi, \delta_2) > 0$ such that for any $t \geq 0$,
\begin{align}
P \left( e^{-2rt} \sup_{-\infty < \theta \leq 0} e^{2r\theta} \| u(\theta) \|^2 + e^{-\gamma t} \sup_{0 \le \theta \leq t} e^{\gamma\theta} \| u(\theta) \|^2 > c_2 \right) < \frac{\delta_2}{8}.
\end{align}
By Chebyshev's inequality  combined with Lemma \ref{c21}, for any $j \in \mathbb{N}$ and $\xi \in L^2_{\mathcal F_0}(\Omega,\mathcal H_r)$, one can find a constant $c_3 = c_3(\xi, j, \delta_2) > 0$ such that for all $t \geq 0$,
\begin{align}\label{c25}
P \left( \sup_{t < \theta \leq t+j} \| u(\theta) \|^2 > c_3 \right) < \frac{\delta_2}{8}.
\end{align}
By \eqref{c24}-\eqref{c25}, for each $j \in \mathbb{N}$ and $\xi \in L^2_{\mathcal F_0}(\Omega,\mathcal H_r)$ there exist $c_4 = c_4(\xi, j,\delta_2) > 0$
such that for any $t \ge 0$
\begin{align}\label{c27}
P \left( \sup_{t \le \theta \le t+j} \| u_{\theta}(\xi) \|_r \le c_4 \right) > 1 - \frac{\delta_2}{4}.
\end{align}
We find from Chebyshev's inequality and Lemma \ref{c26} that for each $j \in \mathbb{N}$ there exists a positive number $c_5 = c_5(\xi, j,\delta_2)$ such that for all $t \ge 0$,
\begin{align}\label{c28}
P \left( \sup_{t \le \theta \le t+j} \| u(\theta, \xi) \|_V \le c_5 \right) > 1 - \frac{\delta_2}{4}.
\end{align}
Let $c_6 = c_4 \vee c_5$. For each $t \ge 0$, define stopping times
\begin{align}\label{c33}
\tau_t^1 &= \inf \{ \theta \ge t : \| u_\theta( \xi) \|_r > c_6 \}, \\
\tau_t^2 &= \inf \{ \theta \ge t : \| u(\theta, \xi) \|_V >c_6 \},
\end{align}
and
\begin{align}\label{c34}
\tau_t = \tau_t^1 \wedge \tau_t^2.
\end{align}
By  \eqref{c27} and \eqref{c28} and the definition of stopping times $\tau_t^1$ and $\tau_t^2$, respectively, we know that
\begin{align}\label{c29}
P(\tau_t^1 < t+j) < \frac{\delta_2}{4}
\end{align}
and
\begin{align}\label{c30}
P(\tau_t^2 < t+j) < \frac{\delta_2}{4}.
\end{align}
By \eqref{c29} and \eqref{c30} we have
\begin{align}\label{c37}
P(\tau_t < t+j) < \frac{\delta_2}{2}.
\end{align}
It follows from \eqref{c31} that
\begin{align}\label{c32}
\begin{split}
& \mathbb{E} \left( \sup_{t_2 \in [t_1, t_1+\eta]} \| u(t_2 \wedge \tau_{t_1}, \xi) - u(t_1, \xi) \|^4 \right) \\
\le& 27 \mathbb{E} \left( \sup_{t_2 \in [t_1, t_1+\eta]} \left\|  \left(e^{-A^\alpha(t_2 \wedge \tau_{t_1} - t_1)}-I\right) u(t_1) \right\|^4 \right) \\
& + 27 \mathbb{E} \left( \sup_{t_2 \in [t_1, t_1+\eta]} \left\| \int_{t_1}^{t_2 \wedge \tau_{t_1}} e^{-A^\alpha(t_2 \wedge \tau_{t_1} - s)} F(\cdot, u(s),u_s)ds \right\|^4 \right) \\
& + 27\mathbb{E} \left( \sup_{t_2 \in [t_1, t_1+\eta]} \left\|\sum^{\infty}_{k=1} \int_{t_1}^{t_2 \wedge \tau_{t_1}} e^{-A^\alpha(t_2 \wedge \tau_{t_1} - s)} (\sigma_{1,k}+\kappa\sigma_{2,k}(u(s))) dW_k(s) \right\|^4 \right),
\end{split}
\end{align}
where $F(x, u(t), u_t) = h(x, u(t)) + f(x, u_t) - \lambda u(t) + g(x)$.

For the first term on the right-hand side of
\eqref{c32}, by Theorem 1.4.3 in \cite{H81}
and the definition of $\tau_{t_1}$, we obtain
\begin{align}
\begin{split}
&\mathbb E\left(
\sup_{t_2\in[t_1,t_1+\eta]}
\left\|
\left(
e^{-A^\alpha(t_2\wedge\tau_{t_1}-t_1)}
-I
\right)u(t_1)
\right\|^4
\right)\\
&=\mathbb E\left(
\mathbf 1_{\{\tau_{t_1}>t_1\}}
\sup_{t_2\in[t_1,t_1+\eta]}
\left\|
\left(
e^{-A^\alpha(t_2\wedge\tau_{t_1}-t_1)}
-I
\right)u(t_1)
\right\|^4
\right)\\
&\le c_7\mathbb E\left(
\mathbf 1_{\{\tau_{t_1}>t_1\}}
\sup_{t_2\in[t_1,t_1+\eta]}
(t_2\wedge\tau_{t_1}-t_1)^2
\|u(t_1)\|_V^4
\right)\\
&\le c_7c_6^4\eta^2.
\end{split}
\end{align}

By \eqref{a5}, Remark \ref{c57}, \eqref{c33}-\eqref{c34} the BDG inequality and the contraction property of \( e^{-A^{\alpha}(t)} \), we derive that for any \( t_1\geq0 \), and \( 0 < \eta < j \),
\begin{align}\label{c35}
\begin{split}
27\mathbb E &\left( \sup_{t_2 \in [t_1, t_1+\eta]} \left\| \int_{t_1}^{t_2\wedge\tau_{t_1}} e^{-A^\alpha(t_2\wedge \tau_{t_1} - s)} F(\cdot,u(s), u_s) ds \right\|^4 \right)\\
&+ 27\mathbb E \left( \sup_{t_2 \in [t_1, t_1+\eta]} \left\| \sum^{\infty}_{k=1}\int_{t_1}^{t_2\wedge\tau_{t_1}} e^{-A^{\alpha}(t_2\wedge \tau_{t_1} - s)}(\sigma_{1,k}+\kappa\sigma_{2,k}(u(s))) dW_k(s) \right\|^4 \right)\\
&\leq 27\mathbb E\left( \int_{t_1}^{(t_1 + \eta)\wedge\tau_{t_1}} \| F(\cdot,u(s),u_s)\| ds \right)^4
\\
&+ 27c_9 \mathbb{E} \left( \sum^{\infty}_{k=1}\int_{t_1}^{(t_1 +\eta)\wedge\tau_{t_1}} \|(\sigma_{1,k}+\kappa\sigma_{2,k}(u(s))) \|^2 ds \right)^2\\
&\le27\mathbb E\left( \int_{t_1}^{(t_1 + \eta)\wedge\tau_{t_1}} \| F(\cdot,u(s),u_s)\| ds \right)^4\\
&
+216 c_9 \mathbb{E} \left(\sum^{\infty}_{k=1}\int_{t_1}^{(t_1 + \eta)\wedge\tau_{t_1}}\|\sigma_{1,k}\|^2ds\right)^2 \\
&+ 864 c_9 \mathbb{E} \left(\int_{t_1}^{(t_1 + \eta)\wedge\tau_{t_1}}(\sum^{\infty}_{k=1}(\beta^2_k\|\kappa\|^2+\gamma^2_k\|\kappa\|^2_{L^{\infty}}\|u(s)\|^2))  ds\right)^2\\
&
\leq 27 c_{10}^4\eta^4 + 216 c_{11}  \eta^2\\
&\leq (27 c^4_{10} j^2+216c_{11})\eta^2,
\end{split}
\end{align}
where \( c_{10} > 0 \) depends on \(  c_6 \).

It follows from \eqref{c32}-\eqref{c35} that
\begin{align}\label{c36}
\begin{split}
\mathbb{E} \left( \sup_{t_2 \in [t_1, t_1+\eta]} \| u(t_2\wedge\tau_{t_1}, \xi) - u(t_1, \xi) \|^4 \right)
&\leq \left( 27c_7c_6^4 + 27 c_{10}^4j^2 + 216c_{11}   \right)\eta^2\\
&:=c_{12}\eta^2.
\end{split}
\end{align}
We can further derive that for any \( \delta_1 > 0 \) and \( t\geq0 \),
\begin{align}\label{c38}
\begin{split}
&P \left\{\tau_t\ge t+j, \sup_{ t_2 \in [t_1, (t_1 + \eta) \wedge (t + j)], t\le t_1\le t+j} \| u(t_2, \xi) - u(t_1, \xi) \| \geq \delta_1 \right\}\\
&\leq P\left\{ \tau_t\ge t+j, 3 \max_{0 \leq m \leq \left[ \frac{j}{\eta} \right]} \sup_{\theta \in [t+m\eta, (t+(m+1)\eta) \wedge (t+j)]} \| u(\theta, \xi) - u(t+m\eta, \xi) \| \geq \delta_1 \right\} \\
& = P\left\{  \tau_t\ge t+j, \max_{0 \leq m \leq \left[ \frac{j}{\eta} \right]} \sup_{\theta \in [t+m\eta, (t+(m+1)\eta) \wedge (t+j)]} \| u(\theta, \xi) - u(t+m\eta, \xi) \| \geq \frac{\delta_1}{3} \right\} \\
& \leq \sum_{m=0}^{\left[ \frac{j}{\eta} \right]} P\left\{ \tau_{t+m\eta}\ge t+j, \sup_{\theta \in [t+m\eta, (t+(m+1)\eta) \wedge (t+j)]} \| u(\theta, \xi) - u(t+m\eta, \xi) \| \geq \frac{\delta_1}{3} \right\} \\
& \leq \left( 1 + \left[ \frac{j}{\eta} \right] \right) \frac{81 c_{12}}{\delta_1^4} \eta^2.
\end{split}
\end{align}
where the last inequality is a consequence of Chebyshev's inequality and estimates \eqref{c36}. Letting
 $$\eta_1 = \left[ \frac{\delta_1^4 \delta_2}{162 c_{12} (j+1)} \right] \wedge j \wedge 1.$$
It follows from \eqref{c37}, \eqref{c38} and the definition of stopping time $\tau_t$ that for any $t \ge0$,
\begin{align}\label{c40}
\begin{split}
& P\left\{ \sup_{t_2 \in [t_1, t_1+\eta_1] \wedge (t+j), \, t \leq t_1 \leq t+j} \| u(t_2, \xi) - u(t_1, \xi) \| \geq \delta_1 \right\} \\
& \leq P\left\{ \tau_t < t+j \right\} \\
&+ P\left\{\tau_t \geq t+j, \sup_{t_2 \in [t_1, (t_1+\eta_1) \wedge (t+j)], \, t \leq t_1 \leq t+k} \| u(t_2, \xi) - u(t_1, \xi) \| \geq \delta_1 \right\} \\
& \leq \frac{\delta_2}{2} + \frac{\delta_2}{2} = \delta_2.
\end{split}
\end{align}
Since $\xi\in L^2_{\mathcal F_0}(\Omega,\mathcal H_r)$
and $\mathcal H_r$ is a space of continuous functions,
for every $j\in\mathbb N$, we have
\[
\lim_{\eta\to0}
\sup_{\substack{-j\le t_1\le t_2\le0\\
t_2-t_1\le\eta}}
\|\xi(t_2)-\xi(t_1)\|=0,
\quad \mathbb P\text{-a.s.}
\]
Consequently, for any $\delta_1,\delta_2>0$,
there exists
$\eta_2=\eta_2(\delta_1,\delta_2,\xi,j)>0$
such that
\begin{align}\label{c41}
\mathbb P\left\{
\sup_{\substack{-j\le t_1\le t_2\le0\\
t_2-t_1\le\eta_2}}
\|u(t_2,\xi)-u(t_1,\xi)\|
\ge\delta_1
\right\}
<\delta_2.
\end{align}
Letting $\eta = \eta_1 \wedge \eta_2$, then \eqref{c39} follows from \eqref{c40} and \eqref{c41} immediately.
The proof is completed.

\end{proof}

\subsection{Spatial tail-estimates of solutions.}
The next lemma is concerned with the uniform
estimates on the tails of solutions to problem \eqref{a1}-\eqref{a2} which are needed for proving
the existence of invariant measures.
Let $\theta:\mathbb{R}^n\to[0,1]$ be a smooth function such that
\begin{equation}\label{4.20}
\theta(x)=0 \quad \text{for } |x|\leq\frac{1}{2}
\quad \text{and} \quad
\theta(x)=1 \quad \text{for } |x|\geq 1.
\end{equation}

Given $m\in\mathbb{N}$, let
$\theta_m(x)=\theta\left(\frac{x}{m}\right)$.
Denote
\begin{equation}
\mathcal E_r=\{\varphi\in\mathcal C_r:\ \forall \epsilon>0,\ \exists L=L(\epsilon)>0,\ \text{if}\ m>L, \text{then}\ \|\theta_m\varphi\|_r<\epsilon\}
\end{equation}
\begin{lem}\label{c63}
Suppose \eqref{a3}-\eqref{a4} and $(H1)$-$(H3)$ hold. Then  for any $\epsilon>0$ and $\xi\in L^2_{\mathcal F_0}(\Omega,\mathcal E_r)$, there exists
a positive integer $N=N(\xi,\epsilon)$, independent of $\varepsilon$,  such that for any $t\geq 0$,
\[
\int_{|x|\ge N} {\E\left( {\left| {u \left( t,\xi \right)}(x) \right|^2 } \right)}  \leq \epsilon e^{-\gamma t}+\epsilon,
\]
where $\gamma$ is the same constant  as that in Lemma \ref{c7}.
\end{lem}
\begin{proof}

By \eqref{a1}, we get
\begin{align}\label{c58}
\begin{split}
d(\theta_m u(t))+&\theta_m(-\Delta)^{\alpha} u(t)dt +\lambda \theta_m u(t)dt=\theta_mh(x,u(t))dt+\theta_mf(u_t)dt+\theta_mg(x)dt\\
&+\varepsilon\sum^{\infty}_{k=1}(\theta_m\sigma_{1,k}(x)+\theta_m\kappa(x) \sigma_{2,k}(u(t)))dW_k(t),
\end{split}
\end{align}
By \eqref{c58}, It\^o's formula and taking the expectation we obtain for all $t > 0$
\begin{align}\label{c59}
\begin{split}
& \mathbb E\left(e^{\gamma t}\|\theta_m u(t)\|^2\right) + 2 \mathbb E \left( \int_0^t e^{\gamma s} ((-\Delta)^{\frac{\alpha}{2}}u(s), (-\Delta)^{\frac{\alpha}{2}}(\theta_m^2u(s))) ) ds \right) \\
&= \mathbb E \left(\| \theta_m \xi(0) \|^2\right) + (\gamma - 2\lambda) \mathbb E \left( \int_0^t e^{\gamma s} \| \theta_m u(s) \|^2 ds \right) \\
&\quad + 2 \mathbb E  \left( \int_0^t e^{\gamma s} (\theta_m u(s), \theta_m h(\cdot, u(s))) ds \right) + 2\mathbb E  \left( \int_0^t e^{\gamma s} (\theta_m u(s), \theta_m f(u_s)) ds \right) \\
&\quad + 2 \mathbb E \left( \int_0^t e^{\gamma s} (\theta_m u(s), \theta_m g(\cdot)) ds \right) \\
&+ \varepsilon^2 \sum_{k=1}^{\infty}\mathbb E  \left(\int_0^t e^{\gamma s} \| \theta_m \sigma_{1,k}
+\theta_m \kappa\sigma_{2,k}(u(s)) \|^2 ds\right).
\end{split}
\end{align}
For the second term on the left-hand side of \eqref{c59} we have
\begin{align}\label{c60}
\begin{split}
&-2\mathbb E\left(
\int_0^t e^{\gamma s}
\left(
(-\Delta)^{\frac{\alpha}{2}}u(s),
(-\Delta)^{\frac{\alpha}{2}}(\theta_m^2u(s))
\right)ds
\right)\\
&\le C(n,\alpha)\mathbb E\left(
\int_0^t e^{\gamma s}
\int_{\mathbb R^n}\int_{\mathbb R^n}
\frac{
|u(x,s)-u(y,s)|
|\theta_m^2(x)-\theta_m^2(y)|
|u(y,s)|
}{
|x-y|^{n+2\alpha}
}\,dx\,dy\,ds
\right)\\
&\le C(n,\alpha)\mathbb E\left(
\int_0^t e^{\gamma s}
\left(
\int_{\mathbb R^n}\int_{\mathbb R^n}
\frac{|u(x,s)-u(y,s)|^2}
{|x-y|^{n+2\alpha}}\,dx\,dy
\right)^{\frac12}
\right.\\
&\qquad\left.
\times
\left(
\int_{\mathbb R^n}|u(y,s)|^2
\int_{\mathbb R^n}
\frac{|\theta_m^2(x)-\theta_m^2(y)|^2}
{|x-y|^{n+2\alpha}}\,dx\,dy
\right)^{\frac12}ds
\right).
\end{split}
\end{align}
From [\cite{GLWH18}, Lemma 3.4], we know that there exists a positive constant $c_1$, independent of $m$ and $y\in\mathbb R^n$, such that
\begin{align}\label{c61}
\begin{split}
\int_{\mathbb R^n}
\frac{|\theta_m^2(x)-\theta_m^2(y)|^2}
{|x-y|^{n+2\alpha}}\,dx\le\frac{c_1}{m^{2\alpha}}
\end{split}
\end{align}
By \eqref{c60}-\eqref{c61}, we get
\begin{align}\label{c62}
\begin{split}
&-2\mathbb E\left(
\int_0^t e^{\gamma s}
\left(
(-\Delta)^{\frac{\alpha}{2}}u(s),
(-\Delta)^{\frac{\alpha}{2}}(\theta_m^2u(s))
\right)ds
\right)\\
&\le \frac{\sqrt{c_1}}{m^\alpha}C(n,\alpha)
\mathbb E\left(
\int_0^t e^{\gamma s}\|u(s)\|
\left(
\int_{\mathbb R^n}\int_{\mathbb R^n}
\frac{|u(x,s)-u(y,s)|^2}
{|x-y|^{n+2\alpha}}\,dx\,dy
\right)^{\frac12}ds
\right)\\
&=\frac{\sqrt{2c_1C(n,\alpha)}}{m^\alpha}
\mathbb E\left(
\int_0^t e^{\gamma s}
\|u(s)\|
\|(-\Delta)^{\frac{\alpha}{2}}u(s)\|\,ds
\right)\\
&\le \frac{\sqrt{2c_1C(n,\alpha)}}{2m^\alpha}
\mathbb E\left(
\int_0^t e^{\gamma s}\|u(s)\|^2\,ds
\right)\\
&+
\frac{\sqrt{2c_1C(n,\alpha)}}{2m^\alpha}
\mathbb E\left(
\int_0^t e^{\gamma s}
\|(-\Delta)^{\frac{\alpha}{2}}u(s)\|^2\,ds
\right).
\end{split}
\end{align}
By \eqref{a3}, for the third term on the left-hand side of \eqref{c59}, we get
\begin{align}
\begin{split}
&2 \mathbb E  \left( \int_0^t e^{\gamma s} (\theta_m u(s), \theta_m h(\cdot, u(s))) ds \right)\\
&=
 2 \mathbb E  \left( \int_0^t e^{\gamma s}\int_{\mathbb R^n} \theta^2_m(x) u(s)h(x, u(s))dx ds \right)   \\
& \le2 \int_0^t e^{\gamma s}\int_{\mathbb R^n}\theta^2_m (x)\psi_1(x)dxds\le2\int_0^t e^{\gamma s}\int_{|x|\ge\frac{m}{2}}\psi_1(x)dxds.
\end{split}
\end{align}
For the fifth term on the right-hand side of \eqref{c59}, by $(H1)$ we get
\begin{align}
\begin{split}
&2\mathbb E  \left( \int_0^t e^{\gamma s} (\theta_m u(s), \theta_m f(u_s)) ds \right)\\
&\le (1+\delta_1) \mathbb E \left( \int_0^t e^{\gamma s} \| \theta_m u(s) \|^2 ds \right)+ L^2_f \nu^{(\gamma)}\mathbb E \left( \int_0^t e^{\gamma s} \| \theta_m u(s) \|^2 ds \right) \\
&+\frac{1}{\delta_1} \int_0^t e^{\gamma s} ds\int_{|x|\ge\frac{m}{2}} |f(0)(x)|^2dx+\frac{L^2_f }{2r-\gamma} \mathbb E(\|\theta_m\xi \|_r^2)\nu^{(2r)}
\end{split}
\end{align}
On the other hand, by Young's inequality we get
\begin{align}
\begin{split}
&2 \mathbb E \left( \int_0^t e^{\gamma s} (\theta_m u(s), \theta_m g(\cdot)) ds \right)
\\
& \leq \delta_2\mathbb E \left( \int_0^t e^{\gamma s} \| \theta_mu(s) \|^2 ds \right) + \frac{1}{\delta_2} \int_{|x|\ge\frac{m}{2}}|g(x)|^2dx\int_0^t e^{\gamma s} ds.
\end{split}
\end{align}
For the last term on the right-hand side of \eqref{c59}, we have from $(H2)$
\begin{align}
\begin{split}
& \varepsilon^2 \sum_{k=1}^{\infty}\mathbb E  \left(\int_0^t e^{\gamma s} \| \theta_m \sigma_{1,k}
+\theta_m \kappa\sigma_{2,k}(u(s)) \|^2 ds\right)\\
& \leq
4\|\kappa\|^2_{L^{\infty}}
\sum_{k=1}^{\infty}\gamma_k^2\mathbb E \left( \int_0^t e^{\gamma s} \| \theta_mu(s) \|^2 ds \right)\nonumber\\&
 + (2\sum_{k=1}^{\infty}\int_{|x|\ge\frac{m}{2}}|\sigma_{1,k}(x)|^2dx
+
4\int_{|x|\ge\frac{m}{2}}|\kappa(x)|^2dx
\sum_{k=1}^{\infty}\beta_k^2) \int_0^t e^{\gamma s} ds.
\end{split}
\end{align}
By \eqref{b8} and the fact $\kappa \in L^2(\mathbb R^n)$, we find that for every $\epsilon > 0$, there exists $N_1 =N_1(\epsilon) > 0$ such that for all $m \ge N_1$
\begin{align}
\begin{split}
&2\sum_{k=1}^{\infty}\int_{|x|\ge\frac{m}{2}}|\sigma_{1,k}(x)|^2dx
+\frac{1}{\delta_2} \int_{|x|\ge\frac{m}{2}}|g(x)|^2dx+
4\int_{|x|\ge\frac{m}{2}}|\kappa(x)|^2dx
\sum_{k=1}^{\infty}\beta_k^2\\
&+\frac{1}{\delta_1} \int_{|x|\ge\frac{m}{2}} |f(0)(x)|^2dx+2\int_{|x|\ge\frac{m}{2}}\psi_1(x)dx\le\frac{\gamma\epsilon}{2 }.
\end{split}
\end{align}
Since
$\xi\in L^2_{\mathcal F_0}(\Omega,\mathcal E_r)$,
we have
\[
\lim_{m\to\infty}
\mathbb E\left(\|\theta_m\xi\|_r^2\right)=0.
\]
Hence, for every $\epsilon>0$, there exists
$N_2>N_1$, independent of $\varepsilon$,
such that for all $m\ge N_2$,
\begin{equation}
\left(
1+\frac{L_f^2\nu^{(2r)}}{2r-\gamma}
\right)
\mathbb E\left(\|\theta_m\xi\|_r^2\right)
\le\epsilon.
\end{equation}

By Lemma \ref{c7}, we obtain
\begin{align}
\begin{split}
&\mathbb E\left(
\int_0^t e^{-\gamma(t-s)}
\left(
\|u(s)\|^2+
\|(-\Delta)^{\frac{\alpha}{2}}u(s)\|^2
\right)ds
\right)\\
&\le
M_1\left(1+\frac{1}{e\gamma}\right)
\mathbb E\left(\|\xi\|_r^2\right)
+
M_1\left(1+\frac{1}{\gamma}\right)\\
&=:M_\xi,
\end{split}
\end{align}
where $M_\xi$ is independent of $m$, $t$ and
$\varepsilon$.

Therefore, for every $\epsilon>0$, there
exists $N_3>0$, independent of
$\varepsilon$, such that for all $m\ge N_3$,
\begin{equation}
\frac{\sqrt{2c_1C(n,\alpha)}M_\xi}
{2m^\alpha}
\le\frac{\epsilon}{2}.
\end{equation}

Combining the above estimates with
\eqref{c59}, and using
\[
2\lambda-\gamma-1-\delta_1-\delta_2
-L_f^2\nu^{(\gamma)}
-4\|\kappa\|_{L^\infty}^2
\sum_{k=1}^{\infty}\gamma_k^2
\ge0,
\]
we obtain
\begin{align}
\begin{split}
&\mathbb E\|\theta_m u(t)\|^2\\
&\le
e^{-\gamma t}
\left(
1+\frac{L_f^2\nu^{(2r)}}{2r-\gamma}
\right)
\mathbb E\|\theta_m\xi\|_r^2\\
&\quad+
\frac{\epsilon}{2}
+
\frac{\sqrt{2c_1C(n,\alpha)}M_\xi}
{2m^\alpha}\\
&\le
\epsilon e^{-\gamma t}+\epsilon,
\end{split}
\end{align}
for all $t\ge0$ and
$m\ge\max\{N_1,N_2,N_3\}$.

Choose a positive integer
$N\ge\max\{N_1,N_2,N_3\}$.
Since $\theta_N(x)=1$ for $|x|\ge N$,
we finally obtain
\begin{align}
\begin{split}
&\int_{|x|\ge N}
\mathbb E|u(t,\xi)(x)|^2\,dx\\
&\le
\mathbb E\|\theta_Nu(t)\|^2\\
&\le
\epsilon e^{-\gamma t}+\epsilon,
\qquad t\ge0.
\end{split}
\end{align}
The proof is complete.

\end{proof}

Next, we improve the tail-estimates obtained by Lemma \ref{c63} for later purpose.
\begin{lem}\label{c64}
Suppose \eqref{a3}-\eqref{a4} and $(H1)$-$(H3)$ hold. Then  for any $0<\varepsilon\le1$ and $\xi\in L^2_{\mathcal F_0}(\Omega,\mathcal E_r)$,
\[
\mathop {\lim \sup }\limits_{m \to \infty } \mathop {\sup }\limits_{t \ge  0 }
  \E\left( {\left\| {\theta_m u_t \left( { \xi } \right)} \right\|_r^2 } \right)  = 0.
\]
\end{lem}
\begin{proof}
Applying the Ito's formula to $e^{\gamma t} \|\theta_m u(t) \|^2$ yields
\begin{align}\label{c65}
\begin{split}
 \mathbb E &\left( \sup_{0 < \tau \leq t} e^{\gamma \tau} \| \theta_m u(\tau) \|^2 \right) \leq \mathbb E \left(\| \theta_m \xi(0) \|^2\right)\\
  &+ \mathbb E \left( \sup_{0< \tau \leq t} \int_0^\tau e^{\gamma \varsigma} (\gamma \| \theta_m u(\varsigma) \|^2 + 2 (\theta_m u(\varsigma), \theta_m h(\cdot, u(\varsigma))) + 2 ( \theta_m u(\varsigma), \theta_m f(u_{\varsigma}) )) d\varsigma \right)
 \\
& + \mathbb E \left( \sup_{0 <\tau\leq t} \int_0^\tau e^{\gamma \varsigma}  2 \left(\theta_m u(\varsigma), \theta_m g(\cdot)\right)d\varsigma \right)\\
&+  \varepsilon^2\sum^{\infty}_{k=1}\mathbb E \left(\sup_{0 <\tau\leq t} \int_0^\tau e^{\gamma \varsigma}  \| \theta_m \sigma_{1,k}
+\theta_m\kappa\sigma_{2,k}(u(\varsigma)) \|^2  d\varsigma \right) \\
&  + 2\varepsilon  \mathbb E\left( \sup_{0 < \tau \leq t}\sum^{\infty}_{k=1}  \int_0^\tau e^{\gamma \varsigma} ( \theta_m u(\varsigma),  \theta_m\sigma_{1,k}
+\theta_m\kappa\sigma_{2,k}(u(\varsigma))) dW_k(\varsigma)  \right).
\end{split}
\end{align}
It follows from \eqref{c5}-\eqref{c6} that
\begin{align}\label{c66}
\begin{split}
&  \mathbb E \left( \sup_{0 < \tau\leq t} \int_0^\tau e^{\gamma \varsigma} \left(\gamma \|\theta_m u(\varsigma) \|^2 + 2 (\theta_m u(\varsigma),\theta_m h(\cdot, u(\varsigma))) + 2 (\theta_m u(\varsigma), \theta_m f(u_{\varsigma}) )\right) d\varsigma \right) \\
&  + \mathbb E \left( \sup_{0 <\tau\leq t} \int_0^\tau e^{\gamma \varsigma}  2 \left(\theta_m u(\varsigma),\theta_m g(\cdot)\right)d\varsigma \right)\\
&+  \varepsilon^2\sum^{\infty}_{k=1}\mathbb E \left(\sup_{0 <\tau\leq t} \int_0^\tau e^{\gamma \varsigma}  \|  \theta_m \sigma_{1,k}
+\theta_m\kappa\sigma_{2,k}(u(\varsigma)) \|^2  d\varsigma \right) \\
& \leq \mathbb E \left(\int_0^t e^{\gamma \varsigma} \left( (\gamma + 1 + \delta_1 + \delta_2 + L^2_f \nu^{(\gamma)} + 4\|\kappa\|^2_{L^{\infty}}
\sum_{k=1}^{\infty}\gamma_k^2) \|\theta_m u(\varsigma) \|^2 \right) d\varsigma\right)\\
& +  \int_0^t e^{\gamma \varsigma} \left( 2 \| \theta_m \psi_1(\cdot) \|_1 + \frac{\|\theta_m f(0) \|^2}{\delta_1} + \frac{\|\theta_m g(\cdot) \|^2}{\delta_2} + 2\sum_{k=1}^{\infty}\|\theta_m\sigma_{1,k}\|^2
+
4\|\theta_m \kappa\|^2
\sum_{k=1}^{\infty}\beta_k^2 \right) d\varsigma \\
&  + \frac{L^2_f}{2r-\gamma} \mathbb E(\| \theta_m\xi \|_r^2) \nu^{(2r)}\\
&\le(\gamma + 1 + \delta_1 + \delta_2 + L^2_f \nu^{(\gamma)} + 4\|\kappa\|^2_{L^{\infty}}
\sum_{k=1}^{\infty}\gamma_k^2)\mathbb E\left(\int_0^te^{\gamma \varsigma} \|\theta_m u(\varsigma) \|^2d\varsigma\right)\\
&+\left( 2 \|\theta_m \psi_1(\cdot) \|_1 + \frac{\|\theta_m f(0) \|^2}{\delta_1} + \frac{\|\theta_m g(\cdot) \|^2}{\delta_2} + 2\sum_{k=1}^{\infty}\|\theta_m \sigma_{1,k}\|^2
+
4\|\theta_m\kappa\|^2
\sum_{k=1}^{\infty}\beta_k^2  \right)\int_0^t e^{\gamma \varsigma} d\varsigma\\
&+\frac{L^2_f}{2r-\gamma} \mathbb E \left(\| \theta_m \xi \|_r^2 \right)\nu^{(2r)}.
\end{split}
\end{align}
By Burkholder-Davis-Gundy (BDG) inequality, we get from \eqref{b6}
\begin{align}\label{c67}
\begin{split}
& 2\varepsilon  \mathbb E\left( \sup_{0 < \tau \leq t}\sum^{\infty}_{k=1}  \int_0^\tau e^{\gamma \varsigma} ( \theta_m u(\varsigma),  \theta_m \sigma_{1,k}
+\theta_m \kappa\sigma_{2,k}(u(\varsigma))) dW_k(\varsigma)  \right) \\
& \leq 12\mathbb E \left( \sum^{\infty}_{k=1}\int_0^t e^{2\gamma \varsigma} \|\theta_m  u(\varsigma) \|^2 \| \theta_m \sigma_{1,k}
+\theta_m \kappa\sigma_{2,k}(u(\varsigma)) \|^2 d\varsigma \right)^{\frac{1}{2}} \\
& \leq 12 \mathbb E\left( \left( \sup_{0 \leq\tau \leq t} e^{\gamma \tau} \|\theta_m  u(\tau) \|^2 \right)^{\frac{1}{2}} \left( \sum^{\infty}_{k=1}\int_0^t e^{\gamma \varsigma} \|\theta_m  \sigma_{1,k}
+\theta_m \kappa\sigma_{2,k}(u(\varsigma)) \|^2 d\varsigma \right)^{\frac{1}{2}} \right)\\
& \leq \frac{1}{2}\mathbb E \left( \sup_{0<\tau \leq t} e^{\gamma \tau} \| \theta_m u(\tau) \|^2 \right) + 72\sum^{\infty}_{k=1} \mathbb E\left(\int_0^t e^{\gamma \varsigma} \|\theta_m \sigma_{1,k}
+\theta_m \kappa\sigma_{2,k}(u(\varsigma))\|^2 d\varsigma\right)\\
&\le \frac{1}{2}\mathbb E \left( \sup_{0<\tau \leq t} e^{\gamma \tau} \| \theta_m u(\tau) \|^2 \right) + 288\|\kappa\|^2_{L^{\infty}}
\sum_{k=1}^{\infty}\gamma_k^2\mathbb E \left( \int^t_0e^{\gamma \varsigma} \|\theta_m  u(\varsigma)\|^2d\varsigma\right)\\
&+72(2\sum_{k=1}^{\infty}\|\theta_m \sigma_{1,k}\|^2
+
4\|\theta_m \kappa\|^2
\sum_{k=1}^{\infty}\beta_k^2)\int^t_0e^{\gamma\varsigma}d\varsigma.
\end{split}
\end{align}
By \eqref{b8} and the fact $\kappa \in L^2(\mathbb R^n)$, we find that for every $\epsilon > 0$, there exists $N_1 =N_1(\epsilon) > 0$ such that for all $m \ge N_1$
\begin{align}\label{c68}
\begin{split}
&\sum_{k=1}^{\infty}\int_{|x|\ge\frac{m}{2}}|\sigma_{1,k}(x)|^2dx
+ \int_{|x|\ge\frac{m}{2}}|g(x)|^2dx+
\int_{|x|\ge\frac{m}{2}}|\kappa(x)|^2dx
\sum_{k=1}^{\infty}\beta_k^2\\
&+ \int_{|x|\ge\frac{m}{2}} |f(0)(x)|^2dx+\int_{|x|\ge\frac{m}{2}}\psi_1(x)dx\le\epsilon.
\end{split}
\end{align}
It follows from \eqref{c65}-\eqref{c68} that
\begin{align}\label{c69}
\mathbb E \left( \sup_{0< \tau \leq t} e^{\gamma \tau} \| \theta_m u(\tau) \|^2 \right) &\leq c_1 \mathbb E(\| \theta_m\xi \|_r^2) + c_2 \int_0^t e^{\gamma \varsigma} \mathbb E \| \theta_m u(\varsigma) \|^2 d\varsigma+ c_3\epsilon \int_0^t e^{\gamma \varsigma} d\varsigma.
\end{align}
Noting that $\xi\in L^2(\Omega, \mathcal E_r)$, by Lemma \ref{c63} combined with \eqref{c69}, we obtain there exists $N_2 > N_1$
such that for all $m> N_2$
\begin{align}
\begin{split}
\mathbb E \left( \sup_{0<\tau \leq t} e^{\gamma \tau} \| u(\tau) \|^2 \right) &\leq c_1 \epsilon + c_4 \int_0^t e^{\gamma \varsigma} \left( \epsilon e^{-\gamma \varsigma} + \epsilon \right) d\varsigma + c_3\epsilon\int^t_0e^{\gamma \varsigma}d\varsigma\\
&\leq c_1 \epsilon  + c_4 \epsilon t + c_5 \epsilon(e^{\gamma t} - 1).
\end{split}
\end{align}
Then
\begin{align}
e^{-\gamma t}\mathbb  E \left( \sup_{0< \tau \leq t} e^{\gamma \tau} \|\theta_m u(\tau) \|^2 \right) \leq c_1 \epsilon e^{-\gamma t} + c_4\epsilon e^{-\gamma t} t + c_5 \epsilon(1 - e^{-\gamma t}).
\end{align}
 We obtain
\begin{align}
\mathbb E \left( \| \theta_m u_t(\xi) \|^2_r \right) \leq c_6 \epsilon e^{-\gamma t} + c_4\epsilon e^{-\gamma t} t + c_5\epsilon (1 - e^{-\gamma t}).
\end{align}
This completes the proof.
 \end{proof}
 \subsection{Tail-estimates with respect to time}
We establish tail-estimates with respect to time for the solution corresponding to a specific initial value.
\begin{lem}\label{c47}
Suppose \eqref{a3}-\eqref{a4} and $(H1)$-$(H3)$ hold. Then for any $\delta > 0$ there exists $T_1 = T_1(\delta) > 0$, independent of $\varepsilon$, such that for $t \ge 0$,
\begin{align}
\sup_{T \ge T_1} \mathbb{E} \left( \sup_{-\infty<\theta \le -T} e^{2r\theta} \| u(t+\theta, 0) \|^2 \right) < \delta.
\end{align}
\end{lem}

\begin{proof} By Lemma \ref{c21} we find that there exist $c_1 > 0$, independent of $\varepsilon$, such that for $t \ge 0$,
\begin{align}\label{c43}
\mathbb{E} \left( \sup_{-\infty < \theta \le 0} e^{2r\theta} \| u(t+\theta, 0) \|^2 \right) < c_1.
\end{align}
Then for any $\delta > 0$ there exists a $T_1 = T_1(\delta) > 0$ such that for $T \ge T_1$ and $t \ge 0$,
\begin{align}\label{c42}
e^{-2r T} \mathbb{E} \left( \sup_{-\infty < \theta \le 0} e^{2r\theta} \| u(t+\theta, 0) \|^2 \right) < e^{-2r T} c_1 < \delta.
\end{align}
By \eqref{c42} we have for every $T \ge T_1$ and $t \ge 0$
\begin{align}\label{c44}
\begin{split}
& \mathbb{E} \left( \sup_{-\infty < \theta \le- T} e^{2r\theta} \| u(t+\theta, 0) \|^2 \right) \\
\le& \mathbb{E} \left( \sup_{-\infty < \theta \le 0} e^{2r(\theta-T)} \| u(t-T+\theta, 0) \|^2 \right) \\
=& e^{-2rT} \mathbb{E} \left( \sup_{-\infty < \theta \le 0} e^{2r\theta} \| u(t-T+\theta, 0) \|^2 \right)
\end{split}
\end{align}
By \eqref{c43}-\eqref{c44} we get that for all $t \ge T \ge T_1$,
\begin{align}\label{c45}
\mathbb{E} \left( \sup_{-\infty < \theta \le -T} e^{2r\theta} \| u(t+\theta, 0) \|^2 \right) < \delta.
\end{align}
In the case that $0 \le t \le T$ we have
\begin{align}\label{c46}
\mathbb{E} \left( \sup_{-\infty < \theta \le -T} e^{2r\theta} \| u(t+\theta, 0) \|^2 \right) \le \sup_{-\infty < \theta \le -T} e^{2r\theta}\mathbb{E} \left(  \| \xi(t+\theta) \|^2 \right) = 0.
\end{align}
Combining \eqref{c45} and \eqref{c46} completes the proof.
\end{proof}

\section{Existence of Invariant Measures}
\setcounter{equation}{0}

This section is devoted to the existence of invariant measures of \eqref{a1}-\eqref{a2} in $\mathcal C_r$. For simplicity, we use $\mathcal{P}_t$ for both the transition probabilities and the Markov semigroup on $\mathcal C_r$ of \eqref{a1}-\eqref{a2}; that is, for every Borel set $A$ of $\mathcal C_r$, we write
\begin{align}
\mathcal{P}_t(\xi, A) = P(u_t(\cdot) \in A \mid u_0(\cdot) = \xi),
\end{align}
and for every bounded Borel function $\phi:\mathcal C_r \to \mathbb{R}$ and probability measure $\mu$ on $\mathcal C_r$,
\begin{align}
(\mathcal{P}_t \phi)(\xi) = \mathbb{E}(\phi(u_t(\xi)), \quad (\mathcal{P}_t^* \mu)(A) = \int_{\mathcal C_r} \mathcal{P}_t(\xi, A) \mu(d\xi).
\end{align}
As usual, we also write $(\phi, \mu) = \int_{C_r} \phi(x) \mu(dx)$.

Recall that a probability measure $\nu$ on $\mathcal C_r$ is invariant for \eqref{a1}-\eqref{a2} if
\[
\mathcal{P}_t^* \nu = \nu \quad \forall t \ge 0.
\]
In Appendix, we have shown that the associated Markov semigroup $\mathcal{P}_t$ is Feller.

In order to establish the existence of invariant measures of \eqref{a1}-\eqref{a2}, we first prove the tightness of a family of probability distributions of the segments of solution.

\begin{lem}\label{d12}
Suppose \eqref{a3}-\eqref{a4} and $(H1)$-$(H3)$ hold. Then the distribution laws of the process $\{u_t(0)\}_{t \ge 0}$ is tight on $\mathcal C_r$.
\end{lem}
\begin{proof}By Lemma \ref{c21}, we infer that there exists $C > 0$ such that for $t \ge 0$,
\[
\mathbb{E}(\|u_t(0)\|_r^2) \le C.
\]
By Chebyshev's inequality, we find that for every $\delta > 0$ there exist $R(\delta) > 0$ such that for all $t \ge 0$
\begin{align*}
P(\|u_t(0)\|_r^2 > R(\delta)) &\le \frac{\mathbb{E}(\|u_t(0)\|_r^2)}{R(\delta)} \le \frac{C}{R(\delta)} < \frac{\delta}{8}.
\end{align*}
This means that for $t \ge 0$,
\begin{align}\label{d3}
P(\|u_t(0)\|_r^2 \le R(\delta)) > 1 - \frac{\delta}{8}.
\end{align}
By Lemma \ref{c26} and Chebyshev's inequality, we have for every $\delta > 0$ and $j \in \mathbb{N}$ there exists $R_j = R_j(\delta, j) > 0$ such that for $t \ge 0$,
\begin{align}\label{d1}
P \left( \sup_{-j \le s \le 0} \| u(t+s, 0) \|^2_V > R_j \right) \le \frac{\mathbb{E} \left( \sup\limits_{-j \le s \le 0} \| u(t+s, 0) \|^2_V \right)}{R_j} < \frac{\delta}{2^{j+3}}.
\end{align}
It follows from \eqref{d1} that for all $t \ge 0$
\begin{align}
P \left( \bigcup_{j=1}^{\infty} \left\{ \sup_{-j \le s \le 0} \| u(t+s, 0) \|_V^2 > R_j \right\} \right) < \sum_{j=1}^{\infty} \frac{\delta}{2^{j+3}} = \frac{\delta}{8},
\end{align}
which implies that
\begin{align}\label{d4}
P \left( \sup_{-j \le s \le 0} \| u(t+s, 0) \|^2_V \le R_j, \text{ for all } j \in \mathbb{N} \right) > 1 - \frac{\delta}{8}.
\end{align}
It follows from Lemma \ref{c64} and Chebyshev's inequality that for each $\delta > 0$ and $j\in\mathbb N$,
\begin{align}
P \left( \sup_{-j \le s \le 0} \int_{|x|>n_{m}}| u(x,t+s) |^2dx \le \frac{1}{2^m}, \text{ for all } m \in \mathbb{N} \right) > 1 - \frac{\delta}{2^{j+3}}.
\end{align}
Then
\begin{align} \label{d28}
\begin{split}
&P \left( \bigcap_{j=1}^{\infty}\left\{ \sup_{-j \le s \le 0} \int_{|x|>n_{m}}| u(x,t+s) |^2dx \le \frac{1}{2^m}, \text{ for all } m \in \mathbb{N}\right\} \right) \\
&> 1 - \sum^{\infty}_{j=1}\frac{\delta}{2^{j+3}}=1-\frac{\delta}{8}.
\end{split}
\end{align}
By Lemma \ref{c47}, we infer that for each $\delta > 0$ and $m \in \mathbb{N}$, there exists an integer $N_m = N_m(\delta, m)$ such that for all $t \ge 0$
\[
\mathbb{E} \left( \sup_{-\infty < \theta \le -N_m} e^{2r\theta} \| u(t+\theta, 0) \|^2 \right) < \frac{\delta}{2^{2m+3}},
\]
and hence for all $t \ge 0$ and $m \in \mathbb{N}$,
\begin{align}\label{d2}
\begin{split}
& P \left( \left\{ \sup_{-\infty < \theta \le -N_m} e^{2r\theta} \| u(t+\theta, 0) \|^2 > \frac{1}{2^m} \right\} \right) \\
\le& 2^m \mathbb{E} \left( \sup_{-\infty < \theta \le -N_m} e^{2r\theta} \| u(t+\theta, 0) \|^2 \right) < \frac{\delta}{2^{m+3}}.
\end{split}
\end{align}
It follows from \eqref{d2} that for all $t \ge 0$,
\begin{align*}
& P \left( \bigcup_{m=1}^{\infty} \left\{ \sup_{-\infty < \theta \le -N_m} e^{2r\theta} \| u(t+\theta, 0) \|^2 > \frac{1}{2^m} \right\} \right) \\
\le& \sum_{m=1}^{\infty} \frac{\delta}{2^{m+3}} = \frac{\delta}{8},
\end{align*}
which shows that for $t \ge 0$,
\begin{align}\label{d5}
P \left( \left\{ \sup_{-\infty < \theta \le -N_m} e^{2r\theta} \| u(t+\theta, 0) \|^2 \le \frac{1}{2^m}, \text{ for all } m \in \mathbb{N} \right\} \right) > 1 - \frac{\delta}{8}.
\end{align}

From Lemma \ref{c48}, it follows that for given $j, m \in \mathbb{N}$, there exist $\chi_{j,m,\delta} = \chi(j, m, \delta) \in (0,1)$ such that for all $t \ge 0$
\[
P \left( \left\{ \sup_{\varsigma,s \in [-j,0],|\varsigma-s|<\chi_{j,m,\delta}}  \| u(t+\varsigma, 0) - u(t+s, 0) \| > \frac{1}{2^m} \right\} \right) < \frac{\delta}{2^{m+j+3}}
\]
and hence we get for all $t \ge 0$
\begin{align*}
& P \left( \bigcup_{m=1}^{\infty} \left\{\sup_{\varsigma,s \in [-j,0],|\varsigma-s|<\chi_{j,m,\delta}}\| u(t+\varsigma, 0) - u(t+s, 0) \| > \frac{1}{2^m} \right\} \right) \\
<& \sum_{m=1}^{\infty} \frac{\delta}{2^{m+j+3}} = \frac{\delta}{2^{j+3}}.
\end{align*}
This implies that
\[
P(B_j) > 1 - \frac{\delta}{2^{j+3}},
\]
where $B_j = \left\{ \sup\limits_{\varsigma,s \in [-j,0],|\varsigma-s|<\chi_{j,m,\delta}} \| u(t+\varsigma, 0) - u(t+s, 0) \| \le \frac{1}{2^m}, \text{ for all } m \in \mathbb{N} \right\}$.

Then
\begin{align}\label{d6}
P \left( \bigcap_{j=1}^{\infty} B_j \right) > 1 - \sum_{j=1}^{\infty} \frac{\delta}{2^{j+3}} = 1 - \frac{\delta}{8 }.
\end{align}

Given $\delta > 0$ and $j \in \mathbb{N}$, set
\begin{align}
Y_{1,\delta} &= \left\{ v \in \mathcal C_r : \sup_{s \le 0} e^{2rs} \|v(s)\|^2 \le R(\delta) \right\}, \\
Y_{2,\delta} &= \left\{ v \in \mathcal C_r : \sup_{-j \le s \le 0} \|v(s)\|^2_V \le R_j, \text{ for all } j \in \mathbb{N} \right\},\label{d9} \\
Y_{3,j,\delta} &= \left\{ v \in\mathcal C_r : \sup_{\varsigma,s \in [-j,0],|\varsigma-s|<\chi_{j,m,\delta}}\|v(\varsigma) - v(s)\| \le \frac{1}{2^m}, \text{ for all } m \in \mathbb{N} \right\},\label{d11} \\
Y_{4,j,\delta} &= \left\{ v \in \mathcal C_r : \sup_{-\infty < \theta \le -N_m} e^{2r\theta} \|v(\theta)\|^2 \le \frac{1}{2^m}, \text{ for all } m \in \mathbb{N} \right\}\label{d7},\\
Y_{5,\delta}
&=
\Bigg\{
v\in\mathcal C_r:
\sup_{-j\le s\le0}
\int_{|x|>n_{m}}
|v(s,x)|^2\,dx
\le 2^{-m},\
\text{for all }j,m\in\mathbb N
\Bigg\}
\label{d25},
\end{align}
and
\begin{align}\label{d8}
Y_{\delta} = Y_{1,\delta} \cap Y_{2,\delta} \cap \left( \bigcap_{j=1}^{\infty} Y_{3,j,\delta} \right) \cap Y_{4,\delta} \cap \left( \bigcap_{j=1}^{\infty} Y_{5,j,\delta} \right).
\end{align}
By \eqref{d3}, \eqref{d4}, \eqref{d28}, \eqref{d5} and \eqref{d6} we get, for all $t \ge 0$,
\[
P \left( \{ u_t(0) \in Y_{\delta} \} \right) > 1 - \delta.
\]

It remains to show that $Y_{\delta}$ is precompact subset of $\mathcal C_r$. Given $\eta > 0$, choose an integer $m_0 = m_0(\eta) \in \mathbb{N}$ such that $2^{m_0} > \frac{8}{\eta^2}$. Then by \eqref{d7} we obtain
\begin{align}\label{d10}
\sup_{-\infty < \theta \le -N_{m_0}} e^{2r\theta} \|v(\theta)\|^2 \le \frac{1}{2^{m_0}}<\frac{\eta^2}{8}, \quad \forall v \in Y_\delta.
\end{align}

Let $  C_r([-N_{m_0}, 0]; H)$ be the space $ C([-N_{m_0}, 0]; H)$ equipped with the norm
\[
\| \varphi \|_{C_r([-N_{m_0}, 0]; H)} = \sup_{-N_{m_0} \le s \le 0} e^{rs} \| \varphi(s) \|, \quad \forall \varphi \in C_r([-N_{m_0}, 0]; H).
\]
It is obvious that the two norms, $\| \cdot \|_{C_r([-N_{m_0}, 0]; H)}$ and $\| \cdot \|_{C([-N_{m_0}, 0]; H)}$, are equivalent. If we can prove the set
$\{ v|_{[-N_{m_0}, 0]} : v \in Y_\delta \}$
is precompact in $C([-N_{m_0}, 0]; H)$, then the set
$
\{ v|_{[-N_{m_0}, 0]} : v \in Y_\delta \}$
is also precompact in $C_r([-N_{m_0}, 0]; H)$, and thus it has a finite open cover of balls with radii $\frac{\eta}{2}$ in $C_r([-N_{m_0}, 0]; H)$, which along with \eqref{d10} implies that the set $Y_\delta$ has a finite open cover of balls with radii $\eta$ in $C_r$. Since $\eta > 0$ is arbitrary, we find that the set $Y_\delta$ is precompact in $\mathcal C_r$.

It remains to prove that the set $\{ v|_{[-N_{m_0}, 0]} : v \in Y_\delta \}$ is precompact in $C([-N_{m_0}, 0]; H)$. To that end, by the Arzela-Ascoli theorem, for every sequence $\{ \varphi^k \}_{k=1}^\infty$ in $Y_\delta$, one needs to check:

(i) For every $r \in [-N_{m_0}, 0]$, the set $\{ \varphi^l(r) \}_{l=1}^\infty$ is precompact in $H$;

and

(ii) $\{ \varphi^l \}_{l=1}^\infty$ is equicontinuous in $C([-N_{m_0}, 0]; H)$.

We first verify (i). Fix
$s\in[-N_{m_0},0]$ and let
$\{\varphi^l\}_{l=1}^{\infty}$ be an
arbitrary sequence in $Y_\delta$.

Choose $j\in\mathbb N$ such that
$j\ge N_{m_0}$. By the definition of
$Y_{2,\delta}$, we have
\begin{equation}
\sup_{l\in\mathbb N}
\|\varphi^l(s)\|_V^2
\le R_j.
\end{equation}

For every $m\in\mathbb N$, by the
definition of $Y_{5,\delta}$,
there exists $n_{m}>0$ such that
\begin{equation}
\sup_{l\in\mathbb N}
\int_{|x|>n_{m}}
|\varphi^l(s,x)|^2\,dx
\le\frac{1}{2^m}.
\end{equation}

For any fixed $m\in\mathbb N$, the
restrictions
\[
\left\{
\varphi^l(s)|_{B_{n_{m}}}
:l\in\mathbb N
\right\}
\]
are bounded in
$H^\alpha(B_{n_{m}})$.

Since $B_{n_{m}}$ is bounded,
the embedding
\[
H^\alpha(B_{n_{m}})
\hookrightarrow
L^2(B_{n_{m}})
\]
is compact.

Consequently, the sequence
$\{\varphi^l(s)\}_{l=1}^{\infty}$
is relatively compact in
$L^2(B_{n_{m}})$ for every
$m\in\mathbb N$.

Combining this local compactness
with the uniform spatial tail
estimate, we conclude that
$\{\varphi^l(s)\}_{l=1}^{\infty}$
is relatively compact in
$H$.
Thus, condition (i) is satisfied.

On the other hand, by \eqref{d11} and \eqref{d8}, we see that the sequence $\{ \varphi^k \}_{k=1}^\infty$ is indeed equicontinuous in $C([-N_{m_0}, 0]; H)$ and thus (ii) is also fulfilled. This completes the proof.
\end{proof}

We mentioned that the subset $Y_{1,\delta}$ can be removed from the definition of $Y_\delta$ in \eqref{d8}.

The next result is concerned with the existence of invariant measures of \eqref{a1}-\eqref{a2} on $C_r$.

\begin{thm}\label{d24}
Suppose \eqref{a3}-\eqref{a4} and $(H1)$-$(H3)$ hold. Then problem \eqref{a1}-\eqref{a2} has an invariant measure on $\mathcal C_r$.
\end{thm}
\begin{proof} For each $n \in \mathbb{N}$, define a probability measure $\mu_n$ by
\[
\mu_n(A) = \frac{1}{n} \int_0^n P(u_t(\cdot) \in A \mid u_0(\cdot) = 0) \, dt \quad \text{for any } A \in \mathcal{B}(\mathcal C_r).
\]
It follows from Lemma \ref{d12} that the sequence $\{\mu_n\}_{n=1}^\infty$ is tight on $C_r$. Therefore, there exists a probability measure $\mu$ on $\mathcal C_r$ and a subsequence (which is still denoted by $\{\mu_{n}\}_{n=1}^\infty$) such that $\mu_{n} \to \mu$ weakly as $n\to \infty$.

An application of Krylov-Bogoliubov's theorem implies that $\mu$ is an invariant measure associated with \eqref{a1}-\eqref{a2} which completes the proof.
\end{proof}
\section{ Upper semicontinuity of the set of  invariant measures}
In this section, we investigate the dependence of invariant measures on the noise intensity. Assuming that the limit system admits invariant measures,  we apply the approach developed in \cite{LWW22} to establish the upper semicontinuity of the family of invariant measures with respect to the noise intensity. Throughout this section, the solution of system \eqref{a1}--\eqref{a2} corresponding to the initial datum $\xi \in\mathcal C_r$ is denoted by $u^\varepsilon(t;\xi)$ in order to emphasize its dependence on the parameter $\varepsilon$.

 In what follows, we denote by $X$ a separable Banach space with norm $\|\cdot\|_X$. Let $C_b(X)$ be the space of bounded continuous functions $\varphi: X \to \mathbb{R}$ endowed with norm
\[
\| \varphi \|_\infty = \sup_{x \in X} |\varphi(x)|.
\]
Denote by $L_b(X)$ the space of bounded Lipschitz functions on $X$ which consists of all functions $\varphi \in C_b(X)$ such that
\[
\text{Lip}(\varphi) := \sup_{x_1, x_2 \in X, x_1
\neq x_2} \frac{|\varphi(x_1) - \varphi(x_2)|}{\|x_1 - x_2\|_X} < \infty.
\]
The space $L_b(X)$ is endowed with the norm
\[
\| \varphi \|_{L} = \| \varphi \|_\infty + \text{Lip}(\varphi).
\]
Let $\mathcal{P}(X)$ be the set of probability measures on $(X, \mathcal{B}(X))$, where $\mathcal{B}(X)$ is the Borel $\sigma$-algebra of $X$. Given $\varphi \in C_b(X)$ and $\mu \in \mathcal{P}(X)$, we write
\[
(\varphi, \mu) = \int_X \varphi(x) \, \mu(dx).
\]
Recall that a sequence $\{\mu_n\}_{n=1}^\infty \subseteq \mathcal{P}(X)$ is weakly convergent to $\mu$ if for every $\varphi \in C_b(X)$,
\[
\lim_{n \to \infty} (\varphi, \mu_n) = (\varphi, \mu).
\]
Define a metric on $\mathcal{P}(X)$ by
\[
d_{\mathcal{P}(X)}(\mu_1, \mu_2) = \sup_{\substack{\varphi\in L_b(X)\\ \|\varphi\|_L\le 1}}|(\varphi,\mu_1)-(\varphi,\mu_2)|, \quad \forall \mu_1, \mu_2 \in \mathcal{P}(X).
\]
Then $(\mathcal{P}(X), d_{\mathcal{P}(X)})$ is a Polish space. Moreover, a sequence $\{\mu_n\}_{n=1}^\infty \subseteq \mathcal{P}(X)$ converges to $\mu$ in $(\mathcal{P}(X), d_{\mathcal{P}(X)})$ if and only if $\{\mu_n\}_{n=1}^\infty$ converges to $\mu$ weakly.

\begin{lem}\label{f7} Suppose \eqref{a3}-\eqref{a4} and $(H1)-(H2)$ hold. Then for every compact set $\mathcal K \subseteq\mathcal C_r$, $t \ge 0$ and $\varepsilon_1, \varepsilon_2 \in (0, 1]$, there exist positive constants $c$ and $C$, independent of $\varepsilon_1$ and $\varepsilon_2$, such that
\[
\sup_{\xi \in\mathcal K} \mathbb{E} \|u_t^{\varepsilon_1}(\xi) - u_t^{\varepsilon_2}(\xi)\| \le C e^{ct} |\varepsilon_1 - \varepsilon_2|.
\]
\end{lem}
\begin{proof}With a slight abuse of notation,, we set $\bar{u} = u^{\varepsilon_1} - u^{\varepsilon_2}$, from \eqref{a1}, and observe that
\begin{align*}
&d\bar{u}(t) + (-\Delta)^{\alpha} \bar{u}(t)dt + \lambda \bar{u}(t) dt = (h(x, u^{\varepsilon_1}(t)) - h(x, u^{\varepsilon_2}(t))) dt \\
&+ (f(u^{\varepsilon_1}_t) - f(u^{\varepsilon_2}_t)) dt + \sum^{\infty}_{k=1}(\varepsilon_1 (\sigma_{1,k}+\kappa\sigma_{2,k}(u^{\varepsilon_1}(t)) ) - \varepsilon_2  (\sigma_{1,k}+\kappa\sigma_{2,k}(u^{\varepsilon_2} (t)) )) dW_k(t).
\end{align*}
Applying It\^o's formula to
$e^{\gamma t}\|\bar u(t)\|^2$,
taking the supremum over
$[0,t]$ and then taking
expectation, we obtain
\begin{align}\label{f1}
\begin{split}
&\mathbb E\left(
\sup_{0\le\varsigma\le t}
e^{\gamma\varsigma}
\|\bar u(\varsigma)\|^2
\right)\\
&\le
\gamma
\mathbb E\left(\sup_{0\le\varsigma\le t}\int_0^\varsigma e^{\gamma s}
\|\bar u(s)\|^2\,ds
\right)\\
&\quad+
2\mathbb E\left(
\sup_{0\le\varsigma\le t}\int_0^\varsigma e^{\gamma s}
(\bar u(s),
h(\cdot,u^{\varepsilon_1}(s))
-h(\cdot,u^{\varepsilon_2}(s)))
\,ds
\right)\\
&\quad+
2\mathbb E\left(
\sup_{0\le\varsigma\le t}\int_0^\varsigma e^{\gamma s}
(\bar u(s),
f(u_s^{\varepsilon_1})
-f(u_s^{\varepsilon_2}))
\,ds
\right)\\
&\quad+
\mathbb E\left(
\int_0^t e^{\gamma s}
\sum_{k=1}^{\infty}
\Big\|
\varepsilon_1
\big(\sigma_{1,k}
+\kappa\sigma_{2,k}(u^{\varepsilon_1}(s))\big)
-\varepsilon_2
\big(\sigma_{1,k}
+\kappa\sigma_{2,k}(u^{\varepsilon_2}(s))\big)
\Big\|^2\,ds
\right)\\
&\quad+
2\mathbb E\left(
\sup_{0\le\varsigma\le t}
\left|
\sum_{k=1}^{\infty}
\int_0^\varsigma e^{\gamma s}
\Big(
\bar u(s),
\varepsilon_1
\big(\sigma_{1,k}
+\kappa\sigma_{2,k}(u^{\varepsilon_1}(s))\big)
-\varepsilon_2
\big(\sigma_{1,k}
+\kappa\sigma_{2,k}(u^{\varepsilon_2}(s))\big)
\Big)\,dW_k(s)
\right|
\right).
\end{split}
\end{align}

It follows from \eqref{a5} that
\begin{align}
\begin{split}
&\mathbb{E} \left(\sup_{0\le\varsigma\le t}\int_0^\varsigma  e^{\gamma \varsigma} (\gamma \|\bar{u}(s)\|^2 + 2( \bar{u}(s), h(\cdot, u^{\varepsilon_1}(s)) - h(\cdot, u^{\varepsilon_2}(s)) )) ds \right) \\
&\le (\gamma + 2\|\psi_4\|_{L^{\infty}(\mathbb R^n)}) \mathbb{E} \left(\int_0^t e^{\gamma s} \|\bar{u}(s)\|^2 ds\right).
\end{split}
\end{align}
By $(H1)$  we obtain
\begin{align*}
&2\mathbb{E} \left(  \sup_{0\le\varsigma\le t}\int_0^\varsigma  e^{\gamma s} ( \bar{u}(s), f(u^{\varepsilon_1}_s) - f(u^{\varepsilon_2}_s) ) ds \right) \\
&\le (1 + L_f^2 \nu^{(\gamma)}) \mathbb{E} \int_0^t e^{\gamma s} \|\bar{u}(s)\|^2 ds.
\end{align*}
By $(H2)$ we have

\begin{align}
\begin{split}
&\mathbb E\left(
\int_0^t e^{\gamma s}
\sum_{k=1}^{\infty}
\Big\|
\varepsilon_1
\big(\sigma_{1,k}
+\kappa\sigma_{2,k}(u^{\varepsilon_1}(s))\big)
-\varepsilon_2
\big(\sigma_{1,k}
+\kappa\sigma_{2,k}(u^{\varepsilon_2}(s))\big)
\Big\|^2\,ds
\right)\\
&\le
2\varepsilon_1^2
\mathbb E\left(
\int_0^t e^{\gamma s}
\sum_{k=1}^{\infty}
\Big\|
\kappa\big(
\sigma_{2,k}(u^{\varepsilon_1}(s))
-\sigma_{2,k}(u^{\varepsilon_2}(s))
\big)
\Big\|^2\,ds
\right)\\
&\quad+
2(\varepsilon_1-\varepsilon_2)^2
\mathbb E\left(
\int_0^t e^{\gamma s}
\sum_{k=1}^{\infty}
\Big\|
\sigma_{1,k}
+\kappa\sigma_{2,k}(u^{\varepsilon_2}(s))
\Big\|^2\,ds
\right)\\
&\le
2\varepsilon_1^2
\|\kappa\|_{L^\infty}^2
\sum_{k=1}^{\infty}\alpha_k^2
\mathbb E\left(
\int_0^t e^{\gamma s}
\|u^{\varepsilon_1}(s)
-u^{\varepsilon_2}(s)\|^2\,ds
\right)\\
&\quad+
4(\varepsilon_1-\varepsilon_2)^2
\sum_{k=1}^{\infty}\|\sigma_{1,k}\|^2
\int_0^t e^{\gamma s}\,ds\\
&\quad+
4(\varepsilon_1-\varepsilon_2)^2
\mathbb E\left(
\int_0^t e^{\gamma s}
\sum_{k=1}^{\infty}
\|\kappa\sigma_{2,k}(u^{\varepsilon_2}(s))\|^2
\,ds
\right)\\
&\le
2\varepsilon_1^2
\|\kappa\|_{L^\infty}^2
\sum_{k=1}^{\infty}\alpha_k^2
\mathbb E\left(
\int_0^t e^{\gamma s}
\|\bar u(s)\|^2\,ds
\right)\\
&\quad+
4(\varepsilon_1-\varepsilon_2)^2
\sum_{k=1}^{\infty}\|\sigma_{1,k}\|^2
\int_0^t e^{\gamma s}\,ds\\
&\quad+
8(\varepsilon_1-\varepsilon_2)^2
\|\kappa\|^2
\sum_{k=1}^{\infty}\beta_k^2
\int_0^t e^{\gamma s}\,ds\\
&\quad+
8(\varepsilon_1-\varepsilon_2)^2
\|\kappa\|_{L^\infty}^2
\sum_{k=1}^{\infty}\gamma_k^2
\mathbb E\left(
\int_0^t e^{\gamma s}
\|u^{\varepsilon_2}(s)\|^2\,ds
\right).
\end{split}
\end{align}

By $(H2)$ and BDG inequality, we get

\begin{align}\label{f2}
\begin{split}
&2\mathbb E\left(
\sup_{0\le\varsigma\le t}
\left|
\sum_{k=1}^{\infty}
\int_0^\varsigma e^{\gamma s}
\Big(
\bar u(s),
\varepsilon_1
\big(\sigma_{1,k}
+\kappa\sigma_{2,k}(u^{\varepsilon_1}(s))\big)
-\varepsilon_2
\big(\sigma_{1,k}
+\kappa\sigma_{2,k}(u^{\varepsilon_2}(s))\big)
\Big)\,dW_k(s)
\right|
\right)\\
&\le
2\varepsilon_1\mathbb E\left(
\sup_{0\le\varsigma\le t}
\left|
\sum_{k=1}^{\infty}
\int_0^\varsigma e^{\gamma s}
\Big(
\bar u(s),
\kappa\big(
\sigma_{2,k}(u^{\varepsilon_1}(s))
-\sigma_{2,k}(u^{\varepsilon_2}(s))
\big)
\Big)\,dW_k(s)
\right|
\right)\\
&\quad+
2|\varepsilon_1-\varepsilon_2|
\mathbb E\left(
\sup_{0\le\varsigma\le t}
\left|
\sum_{k=1}^{\infty}
\int_0^\varsigma e^{\gamma s}
\Big(
\bar u(s),
\sigma_{1,k}
+\kappa\sigma_{2,k}(u^{\varepsilon_2}(s))
\Big)\,dW_k(s)
\right|
\right)\\
&\le
c\varepsilon_1\mathbb E\left(
\int_0^t e^{2\gamma s}
\|\bar u(s)\|^2
\sum_{k=1}^{\infty}
\Big\|
\kappa\big(
\sigma_{2,k}(u^{\varepsilon_1}(s))
-\sigma_{2,k}(u^{\varepsilon_2}(s))
\big)
\Big\|^2\,ds
\right)^{\frac12}\\
&\quad+
c|\varepsilon_1-\varepsilon_2|
\mathbb E\left(
\int_0^t e^{2\gamma s}
\|\bar u(s)\|^2
\sum_{k=1}^{\infty}
\Big\|
\sigma_{1,k}
+\kappa\sigma_{2,k}(u^{\varepsilon_2}(s))
\Big\|^2\,ds
\right)^{\frac12}\\
&\le
c\varepsilon_1\mathbb E\left[
\left(
\sup_{0\le\tau\le t}
e^{\gamma\tau}\|\bar u(\tau)\|^2
\right)^{\frac12}
\left(
\int_0^t e^{\gamma s}
\sum_{k=1}^{\infty}
\Big\|
\kappa\big(
\sigma_{2,k}(u^{\varepsilon_1}(s))
-\sigma_{2,k}(u^{\varepsilon_2}(s))
\big)
\Big\|^2\,ds
\right)^{\frac12}
\right]\\
&\quad+
c|\varepsilon_1-\varepsilon_2|
\mathbb E\left[
\left(
\sup_{0\le\tau\le t}
e^{\gamma\tau}\|\bar u(\tau)\|^2
\right)^{\frac12}
\left(
\int_0^t e^{\gamma s}
\sum_{k=1}^{\infty}
\Big\|
\sigma_{1,k}
+\kappa\sigma_{2,k}(u^{\varepsilon_2}(s))
\Big\|^2\,ds
\right)^{\frac12}
\right]\\
&\le
\frac12\mathbb E\left(
\sup_{0\le\tau\le t}
e^{\gamma\tau}\|\bar u(\tau)\|^2
\right)\\
&\quad+
c\varepsilon_1^2\mathbb E\left(
\int_0^t e^{\gamma s}
\sum_{k=1}^{\infty}
\Big\|
\kappa\big(
\sigma_{2,k}(u^{\varepsilon_1}(s))
-\sigma_{2,k}(u^{\varepsilon_2}(s))
\big)
\Big\|^2\,ds
\right)\\
&\quad+
c(\varepsilon_1-\varepsilon_2)^2
\mathbb E\left(
\int_0^t e^{\gamma s}
\sum_{k=1}^{\infty}
\Big\|
\sigma_{1,k}
+\kappa\sigma_{2,k}(u^{\varepsilon_2}(s))
\Big\|^2\,ds
\right)\\
&\le
\frac12\mathbb E\left(
\sup_{0\le\tau\le t}
e^{\gamma\tau}\|\bar u(\tau)\|^2
\right)\\
&\quad+
c\varepsilon_1^2
\|\kappa\|_{L^\infty}^2
\sum_{k=1}^{\infty}\alpha_k^2
\mathbb E\left(
\int_0^t e^{\gamma s}
\|\bar u(s)\|^2\,ds
\right)\\
&\quad+
2c(\varepsilon_1-\varepsilon_2)^2
\sum_{k=1}^{\infty}\|\sigma_{1,k}\|^2
\int_0^t e^{\gamma s}\,ds\\
&\quad+
4c(\varepsilon_1-\varepsilon_2)^2
\|\kappa\|^2
\sum_{k=1}^{\infty}\beta_k^2
\int_0^t e^{\gamma s}\,ds\\
&\quad+
4c(\varepsilon_1-\varepsilon_2)^2
\|\kappa\|_{L^\infty}^2
\sum_{k=1}^{\infty}\gamma_k^2
\mathbb E\left(
\int_0^t e^{\gamma s}
\|u^{\varepsilon_2}(s)\|^2\,ds
\right).
\end{split}
\end{align}

It follows from \eqref{f1}-\eqref{f2} and Lemma \ref{c7} that for any $\xi\in\mathcal K $ and $t > 0$,

\begin{align}\label{f8}
\begin{split}
&\mathbb E\left(
\sup_{0\le\varsigma\le t}
e^{\gamma\varsigma}
\|\bar u(\varsigma)\|^2
\right)\\
&\le
2\left(
1+\gamma
+2\|\psi_4\|_{L^\infty(\mathbb R^n)}
+L_f^2\nu^{(\gamma)}
+(2+c)\varepsilon_1^2
\|\kappa\|_{L^\infty}^2
\sum_{k=1}^{\infty}\alpha_k^2
\right)
\int_0^t e^{\gamma s}
\mathbb E\|\bar u(s)\|^2\,ds\\
&\quad+
2(4+2c)
(\varepsilon_1-\varepsilon_2)^2
\sum_{k=1}^{\infty}\|\sigma_{1,k}\|^2
\int_0^t e^{\gamma s}\,ds\\
&\quad+
2(8+4c)
(\varepsilon_1-\varepsilon_2)^2
\|\kappa\|^2
\sum_{k=1}^{\infty}\beta_k^2
\int_0^t e^{\gamma s}\,ds\\
&\quad+
2(8+4c)
(\varepsilon_1-\varepsilon_2)^2
\|\kappa\|_{L^\infty}^2
\sum_{k=1}^{\infty}\gamma_k^2
\mathbb E\left(
\int_0^t e^{\gamma s}
\|u^{\varepsilon_2}(s)\|^2\,ds
\right).
\end{split}
\end{align}
where $c_1$ depends on $\mathcal K$ and $t$.

Since $0<\varepsilon_1\le1$, it follows
from \eqref{f8} and Lemma \ref{c7}
that there exist positive constants
$A$ and $c_1$, independent of
$\varepsilon_1$ and $\varepsilon_2$,
such that
\begin{align}\label{d29}
\begin{split}
&\mathbb E\left(
\sup_{0\le\varsigma\le t}
e^{\gamma\varsigma}
\|\bar u(\varsigma)\|^2
\right)\\
&\le
A\int_0^t
\mathbb E\left(
\sup_{0\le\theta\le s}
e^{\gamma\theta}
\|\bar u(\theta)\|^2
\right)ds\\
&\quad+
c_1|\varepsilon_1-\varepsilon_2|^2
(e^{\gamma t}-1),
\end{split}
\end{align}
where
\[
\begin{aligned}
A=2\Bigg(
&1+\gamma
+2\|\psi_4\|_{L^\infty(\mathbb R^n)}
+L_f^2\nu^{(\gamma)}\\
&+(2+c)\|\kappa\|_{L^\infty}^2
\sum_{k=1}^{\infty}\alpha_k^2
\Bigg).
\end{aligned}
\]
By Gronwall's inequality, we obtain
for all $t\ge0$,
\begin{align}
\begin{split}
\mathbb E\left(
\sup_{0\le\varsigma\le t}
e^{\gamma\varsigma}
\|\bar u(\varsigma)\|^2
\right)
\le
c_1|\varepsilon_1-\varepsilon_2|^2
(e^{\gamma t}-1)e^{At}.
\end{split}
\end{align}
Then
\begin{align*}
e^{-\gamma t} \mathbb{E} \left( \sup_{0 \le \varsigma \le t} e^{\gamma \varsigma} \|\bar{u}(\varsigma)\|^2 \right) &\le c_1 (\varepsilon_1 - \varepsilon_2)^2 (1-e^{-\gamma t}) e^{At}
\end{align*}
which together with
$\mathbb{E} (\|\bar{u}_t\|_r^2) \le e^{-\gamma t} \mathbb{E} \left( \sup\limits_{0 \le \varsigma \le t} e^{\gamma \varsigma} \|\bar{u}(\varsigma)\|^2 \right)$
implies that
\[
\mathbb{E} (\|\bar{u}_t\|_r^2) \le c_1 (\varepsilon_1 - \varepsilon_2)^2 (1-e^{-\gamma t}) e^{At}.
\]
This completes the proof.
\end{proof}

Let $\mathcal S^\varepsilon$ denote the set of all invariant measures for system \eqref{a1}-\eqref{a2} with parameter $\varepsilon \in [0,1]$.
We note that all results from previous sections remain valid for $\varepsilon=0$, where the proofs simplify considerably.
Moreover, by Theorem \ref{d24}, under assumptions \eqref{a3}-\eqref{a4} and $(H1)-(H3)$, the set $\mathcal S^\varepsilon$ is nonempty for every $\varepsilon \in [0,1]$.

We are now in a position to present the upper semicontinuity of invariant measures with respect to the noise intensity.

\begin{thm} Suppose \eqref{a3}-\eqref{a4} and $(H1)-(H3)$ hold. Then

$(i)$ The set $\bigcup_{\varepsilon\in[0,1]}\mathcal S^\varepsilon$ is weakly compact.

$(ii)$ If $\varepsilon_n \to \varepsilon_0 \in [0,1]$ and $\mu^{\varepsilon_n} \in \mathcal S^{\varepsilon_n}$, then there exist a subsequence $\varepsilon_{n_k}$ and an invariant measure $\mu^{\varepsilon_0} \in \mathcal S^{\varepsilon_0}$ such that $\mu^{\varepsilon_{n_k}} \to \mu^{\varepsilon_0}$ weakly.
\end{thm}
\begin{proof}
(i) Following the approach of Lemma \ref{d12} and applying Lemmas \ref{c21} and \ref{c26}-\ref{c47}, one can show that for every $\eta > 0$, there exists a compact set $K_{\eta} \subseteq \mathcal C_r $ such that for any initial condition $\xi\in L^2_{\mathcal F_0}(\mathcal C_r)$, there is a time $T_{\xi} > 0$ with the property that for all $t > T_{\xi}$ and $\varepsilon \in [0,1]$
\begin{align}\label{f5}
P(\{u_t^\varepsilon(\xi) \in K_\eta\}) > 1 - \eta.
\end{align}
Suppose $\mu^\varepsilon \in \mathcal S^\varepsilon$ for some $\varepsilon \in [0,1]$. By the invariance of $\mu^\varepsilon$, it follows that for all $t \ge0$,
\begin{align}\label{f3}
\int_{\mathcal C_r} P(\{u_0^\varepsilon(\xi) \in K_\eta\}) \mu^\varepsilon(d\xi) &= \int_{\mathcal C_r} P(\{u^{\varepsilon}_t(\xi) \in K_\eta\}) \mu^\varepsilon(d\xi).
\end{align}
Note that
\begin{align}\label{f4}
\int_{\mathcal C_r} P(\{u_0^\varepsilon(\xi) \in K_\eta\}) \mu^\varepsilon(d\xi) &= \int_{\mathcal C_r} \mathbf{1}_{K_\eta}(\xi) \, \mu^\varepsilon(d\xi)
= \mu^{\varepsilon}(K_{\eta}).
\end{align}
By \eqref{f3} and \eqref{f4}, we get for all $t \ge 0$
\begin{align*}
\mu^\varepsilon(K_\eta) &= \int_{C_r} \mathbb{P}(\{u_t^\varepsilon(\xi) \in K_\eta\}) \mu^\varepsilon(d\xi),
\end{align*}
which along with \eqref{f5} and Fatou's lemma shows that
\begin{align}\label{f6}
\begin{split}
\mu^\varepsilon(K_\eta) &= \liminf_{t \to \infty} \int_{\mathcal C_r} P(\{u_t^\varepsilon(\xi) \in K_\eta\})\mu^\varepsilon(d\xi) \\
&\ge \int_{\mathcal C_r} \liminf_{t \to \infty} P(\{u_t^\varepsilon(\xi) \in K_\eta\})  \mu^\varepsilon(d\xi) \\
&\ge \int_{\mathcal C_r} (1-\eta)\mu^\varepsilon(d\xi) = 1-\eta.
\end{split}
\end{align}
Since $\mu^\varepsilon \in \mathcal S^\varepsilon$ was arbitrary, we conclude from \eqref{f6} that the family $\bigcup_{\varepsilon\in[0,1]}\mathcal S^{\varepsilon}$ is tight, as required.

(ii) The weak compactness of $\{\mu^{\varepsilon_n}\}$ (from $(i)$) implies the existence of a subsequence $\{\mu^{\varepsilon^{n_m}}\}$ converging weakly to some probability measure $\mu$. By Theorem 6.1 in \cite{LWW22} and Lemma \ref{f7} , this limit $\mu$ must belong to $\mathcal S^{\varepsilon_0}$, which concludes the proof.

\end{proof}
\section{Appendix }
\setcounter{equation}{0}
The operator $P_t$ has the following property:

\begin{lem}
Suppose that \eqref{a3}--\eqref{a6}
and $(H1)$--$(H2)$ hold. Let $\varphi\in C_b(\mathcal C_r)$.
Then, for every $t\geq 0$,
\[
P_t(C_b(\mathcal C_r))
\subseteq C_b(\mathcal C_r).
\]
That is, $\{P_t\}_{t\geq0}$
is a Feller semigroup on $\mathcal C_r$.
\end{lem}
 \begin{proof}Suppose that $\xi_n \to \xi$ in $\mathcal C_r$. For simplicity, we set $u_n(t) = u(t, \xi_n)$, for $t \ge 0$. By \eqref{a1}-\eqref{a2} and applying It\^o's formula, we obtain, for all $0 < \gamma < 2r$ and $t \ge 0$,
\begin{align*}
&e^{\gamma t} \|u_n(t) - u(t)\|^2 +2\lambda\int^t_0e^{\gamma s}\|u_n(s)-u(s)\|^2ds\\
&= \|\xi_n(0) - \xi(0)\|^2 - 2\int_0^t e^{\gamma s} \|(-\Delta)^{\frac{\alpha}{2}} (u_n(s) - u(s))\|^2 \, ds \\
&\quad+\gamma\int^t_0e^{\gamma s}\|u_n(s)-u(s)\|^2ds + 2\int_0^t e^{\gamma s} \bigl(h(\cdot, u_n(s)) - h(\cdot, u(s)), u_n(s) - u(s)\bigr) \, ds \\
&\quad + 2\int_0^t e^{\gamma s} \bigl(f(u_{n,s}) - f(u_s), u_n(s) - u(s)\bigr) \, ds \\
&\quad + \varepsilon^2 \sum^{\infty}_{k=1}\int_0^t e^{\gamma s} \|\kappa\sigma_{2,k}(u_n(s)) -\kappa\sigma_{2,k}(u(s))\|^2 \, ds \\
&\quad + 2\varepsilon \sum^{\infty}_{k=1}\int_0^t e^{\gamma s} \bigl(\kappa\sigma_{2,k}(u_n(s)) - \kappa\sigma_{2,k}(u(s)), u_n(s) - u(s) \bigr)\, dW_k(s).
\end{align*}

Following the argument of \eqref{d29}
and taking into account the contribution
of the initial histories, we obtain
for all $t\ge0$,
\begin{align}
\begin{split}
&\mathbb E\left(
\sup_{0\le\zeta\le t}
e^{\gamma\zeta}
\|u_n(\zeta)-u(\zeta)\|^2
\right)\\
&\le
B\|\xi_n-\xi\|_r^2
+
A\int_0^t
\mathbb E\left(
\sup_{0\le\theta\le s}
e^{\gamma\theta}
\|u_n(\theta)-u(\theta)\|^2
\right)ds,
\end{split}
\end{align}
where
\[
B=2+\frac{2L_f^2\nu^{(2r)}}{2r-\gamma}
\]
and
\[
\begin{aligned}
A=2\Bigg(
&1+\gamma
+2\|\psi_4\|_{L^\infty(\mathbb R^n)}
+L_f^2\nu^{(\gamma)}+(2+c)\|\kappa\|_{L^\infty}^2
\sum_{k=1}^{\infty}\alpha_k^2
\Bigg).
\end{aligned}
\]
By Gronwall's inequality, we obtain
for all $t\ge0$,
\begin{align}
\begin{split}
&\mathbb E\left(
\sup_{0\le\zeta\le t}
e^{\gamma\zeta}
\|u_n(\zeta)-u(\zeta)\|^2
\right)\le
B\|\xi_n-\xi\|_r^2e^{At}.
\end{split}
\end{align}
Furthermore, since $0<\gamma<2r$,
\begin{align}
\begin{split}
&\mathbb E\|u_{n,t}-u_t\|_r^2\\
&\le
e^{-2rt}\|\xi_n-\xi\|_r^2\\
&\quad+
e^{-\gamma t}
\mathbb E\left(
\sup_{0\le\varsigma\le t}
e^{\gamma\varsigma}
\|u_n(\varsigma)-u(\varsigma)\|^2
\right)\\
&\le
(1+B)e^{At}\|\xi_n-\xi\|_r^2.
\end{split}
\end{align}
Hence, for every fixed $t\ge0$,
\[
\lim_{n\to\infty}
\mathbb E\|u_{n,t}-u_t\|_r^2=0
\]
whenever $\xi_n\to\xi$ in $\mathcal C_r$.

It follows that $u_{n,t}$ converges to $u_t$
in probability. This implies, by the continuity of $\varphi$, that $\varphi(u_{n,t})$
converges to $\varphi(u_t)$ in probability. The boundedness of $\varphi$ and the Vitali Theorem yield, in particular,
$\varphi(u_{n,t})$ converges to $\varphi(u_t)$ in $L^1(\Omega)$ and thus
$$|\mathcal P_t\varphi (\xi_n)-\mathcal P_t\varphi (\xi)| \le \mathbb E (|\varphi (u_{n,t})-\varphi (u_t)|)\to 0, n \to \infty.$$
This completes the proof.
\end{proof}

 \smallskip

\section*{Acknowledgments}

T. Zeng was partially supported by the Doctoral
Innovation Fund Program of Southwest Jiaotong
University (Grant No. CX2026YB29) and the
National Natural Science Foundation of China
(NSFC) (Grant Nos. 12501226 and 11971394).

 \section*{Conflicts of Interest}
On behalf of all authors, the corresponding author states that there is no conflict of interest.

\section*{Data Availability Statement}
The authors have nothing to report.


\begin{thebibliography}{99}
\bibitem{AT05}
 S. Abe  and S. Thurner,  \emph{Anomalous diffusion in view of Einstein's 1905 theory of Brownian
motion} Physica. A., 356, 403-7  (2005)





\bibitem{CGSV08}
T. Caraballo, M.~J. Garrido-Atienza, B. Schmalfu{\ss} and J. Valero,
\emph{Non-autonomous and random attractors for delay random semilinear equations without uniqueness},
Discrete Contin. Dyn. Syst., 21,  415--443 (2008)

\bibitem{CGSV10}
T. Caraballo, M.~J. Garrido-Atienza, B. Schmalfu{\ss} and J. Valero,
\emph{Asymptotic behaviour of a stochastic semilinear dissipative functional equation without uniqueness of solutions},
Discrete Contin. Dyn. Syst. Ser. B, 14,  439--455 (2010)



\bibitem{CMV07}
T. Caraballo,  P. Mar\'{\i}n-Rubio and J. Valero,
\emph{Attractors for differential equations with unbounded delays},
J. Differential Equations, 239,  311--342 (2007)

\bibitem{CMV14}
T. Caraballo, F. Morillas and J. Valero,
\emph{On differential equations with delay in Banach spaces and attractors for retarded lattice dynamical systems},
Discrete Contin. Dyn. Syst., 34,  51--77 (2014)



\bibitem{CDJZ20}
L. Chen, Z. Dong, J. Jiang and J. Zhai,
\emph{On limiting behavior of stationary measures for stochastic evolution systems with small noise intensity},
Sci. China Math., 63,  1463--1504 (2020)


\bibitem{CW21}
Z. Chen and B. Wang, \emph{Invariant measures of fractional stochastic delay reaction-diffusion equations on unbounded domains.} Nonlinearity, 34, 3969-4016 (2021)

\bibitem{CW22}
Z. Chen and B. Wang, \emph{Existence, exponential mixing and convergence of periodic measures offractional stochastic delay reaction-diffusion equations on $R^n$.} J. Differ. Equ., 336, 505-564 (2022)


\bibitem{CW25}
Z. Chen and B. Wang,
\emph{Long-term dynamics of fractional stochastic delay reaction-diffusion equations on unbounded domains},
Stoch. Partial Differ. Equ. Anal. Comput., 13,  180--242 (2025)

\bibitem{DZ92}
G. Da Prato and J. Zabczyk,
\emph{Stochastic Equations in Infinite Dimensions},
2nd ed., Cambridge Univ. Press, Cambridge, (1992).


\bibitem{DPV}
E. Di Nezza, G. Palatucci and E. Valdinoci,
Hitchhiker's guide to the fractional Sobolev spaces,
Bull. Sci. Math., 136, 521--573 (2012)





\bibitem{GLWH18}
 A. Gu,  D. Li,  B. Wang, H. Yang, \emph{ Regularity of random attractors for fractional stochasticreaction-diffusion equations on $\mathbb R^n$.} J. Differ. Equ., 264,7094-7137 (2018)

 \bibitem{GM05}
Q. Guan,  Z. Ma, \emph{  Boundary problems for fractional Laplacians.} Stoch. Dyn., 5, 385-424 (2005)
\bibitem{GM06}
Q. Guan,  Z. Ma,\emph{ Reflected symmetric $\alpha$-stable processes and regional fractional Laplacian.} Probab.Theory Relat. Fields 134, 649--694 (2006)
\bibitem{GMU06}
 A. Garroni, S. Muller,\emph{ A variational model for dislocations in the line tension limit.} Arch. Ration.Mech. Anal. 181, 535--578 (2006)


\bibitem{GMR14}
J. Garc\'{\i}a-Luengo, P. Mar\'{\i}n-Rubio and J. Real
\emph{Regularity of pullback attractors and attraction in $H^1$ in arbitrarily large finite intervals for 2D Navier--Stokes equations with infinite delay},
Discrete Contin. Dyn. Syst., 34, 181--201 (2014)



\bibitem{GM16}
  C. Gal and M. Warma,   \emph{Reaction-diffusion equations with fractional diffusion on non-smooth
domains with various boundary conditions}, Discrete Contin. Dyn. Syst., 36 1279-319 (2016)


\bibitem{H81}
D. Henry,
\emph{Geometric Theory of Semilinear Parabolic Equations},
Springer-Verlag, Berlin, (1981).

\bibitem{J09}
M. Jara, \emph{ Nonequilibrium scaling limit for a tagged particle in the simple exclusion process with longjumps.} Commun. Pure Appl. Math. 62, 198-214 (2009)






\bibitem{LBLZ}
H.Lu, P. W. Bates, S. Lu, M. Zhang, \emph{ Dynamics of $3D$ fractional complex Ginzburg-Landau equation.} J. Differ. Equ. 259, 5276-5301 (2015)

\bibitem{LBXZ}
 H.Lu, P. W. Bates, J. Xin  and M.Zhang,   \emph{Asymptotic behavior of stochastic fractional power
dissipative equations on $R^n$} Nonlinear Anal., 128 176-98 (2015)

\bibitem{LBLZ16}
H.Lu, P. W. Bates, S. Lu, M. Zhang, \emph{Dynamics of the 3D fractional Ginzburg-Landau equation withmultiplicative noise on an unbounded domain.} Commun. Math. Sci. 14, 273-295 (2016)

\bibitem{LWW21}
D. Li, B. Wang and X. Wang,
\emph{Periodic measures of stochastic delay lattice systems},
J. Differ. Equ., 272,  74--104 (2021)

\bibitem{LWW22}
D. Li, B. Wang and X. Wang,
\emph{Limiting behavior of invariant measures of stochastic delay lattice systems},
J. Dyn. Differ. Equ., 34, 1453--1487 (2022)

\bibitem{LW26}
D. Li and B. Wang,
\emph{Ergodicity of Nonlinear Stochastic Reaction-Diffusion Equations with Infinite Delay},
J. Differ. Equ.,477  114566 (2026)


\bibitem{LW27}
D. Li and L. Xu,
\emph{Ergodicity of  Stochastic Reaction-Diffusion Equations with Infinite Delay Driven by Nonlinear Noise},
Preprint.

\bibitem{LC19}
L. Liu and T. Caraballo,
\emph{Analysis of a stochastic $2D$-Navier--Stokes model with infinite delay},
J. Dyn. Differ. Equ., 31,  2249--2274 (2019)

\bibitem{MMR11}
P. Mar\'{\i}n-Rubio, A.~M. M\'{a}rquez-Dur\'{a}n and J. Real,
\emph{Pullback attractors for globally modified Navier--Stokes equations with infinite delays},
Discrete Contin. Dyn. Syst., 31, 779--796 (2011)

\bibitem{MRV11}
P. Mar\'{\i}n-Rubio, J. Real and J. Valero,
\emph{Pullback attractors for a two-dimensional Navier--Stokes model in an infinite delay case},
Nonlinear Anal., 74,  2012--2030 (2011)


\bibitem{MK00}
R. Metzler and J. Klafter,
\emph{The random walk's guide to anomalous diffusion: a fractional dynamics approach},
Phys. Rep., 339,  1--77 (2000)

\bibitem{MK04}
R. Metzler and J. Klafter,
\emph{The restaurant at the end of the random walk: recent developments in the description of anomalous transport by fractional dynamics},
J. Phys. A, 37, R161--R208 (2004)

\bibitem{N23}
H.~D. Nguyen,
\emph{Ergodicity of a nonlinear stochastic reaction-diffusion equation with memory},
Stoch. Process. Appl., 155,  147--179 (2023)



\bibitem{SV13}
R.~Servadei, E.~Valdinoci,
\emph{Variational methods for non-local operators of elliptic type},
Discrete Contin. Dyn. Syst., 33, 2105--2137 (2013)

\bibitem{SV14}
R.~Servadei, E.~Valdinoci,
\emph{On the spectrum of two different fractional operators},
Proc. Roy. Soc. Edinburgh Sect. A, 144, 831--855 (2014)


\bibitem{W17}
B. Wang,  \emph{Asymptotic behavior of non-autonomous fractional stochastic reaction-diffusion
equations} Nonlinear Anal., 158, 60--82 (2017)

\bibitem{W19}
B. Wang,
\emph{Dynamics of fractional stochastic reaction-diffusion equations on unbounded domains driven by nonlinear noise},
J. Differ Equations, 268,  1--59 (2019)

\bibitem{WSW19}
 R. Wang, L. Shi, and B. Wang,  \emph{Asymptotic behavior of fractional nonclassical diffusion equationsdriven by nonlinear colored noise on $R^n$.} Nonlinearity 32, 4524--4556 (2019)

\bibitem{WLW}
X. Wang, K. Lu and B. Wang,
\emph{Exponential stability of non-autonomous stochastic delay lattice systems driven by a multiplicative white noise},
J. Dyn. Differ. Equ., 28, 1309--1335 (2016)

\bibitem{WZC20}
J. Wang, C. Zhao and T. Caraballo,
\emph{Invariant measures for the 3D globally modified Navier--Stokes equations with unbounded variable delays},
Commun. Nonlinear Sci. Numer. Simul., 91, 105459 (2020)

\bibitem{WK13}
Y. Wang and P. Kloeden,
\emph{Pullback attractors of a multi-valued process generated by parabolic differential equations with unbounded delays},
Nonlinear Anal., 90,  86--95 (2013)

\bibitem{YCL24}
S. Yang, T. Caraballo and Y. Li,
\emph{Dynamics and stability analysis for stochastic 3D Lagrangian-averaged Navier--Stokes equations with infinite delay on unbounded domains},
Appl. Math. \&, Optim., 89, 11 (2024)




 \end{thebibliography}
\end{document}